\documentclass[11pt,a4paper,reqno]{amsart}
\usepackage[T1]{fontenc}
\usepackage{lmodern}
\usepackage[textwidth=154mm,textheight=230mm,headsep=6mm,centering]{geometry}
\usepackage{amssymb,mathtools}
\usepackage[expansion=false]{microtype}
\usepackage[unicode,hidelinks,bookmarksnumbered,bookmarksdepth=2]{hyperref}
\hypersetup{pdfauthor={Suman Chakraborty},
 pdftitle={Breaking the Gaussian barrier for subset sums}}
\newcommand{\R}{\mathbb R}
\newcommand{\C}{\mathbb C}
\newcommand{\E}{\mathbb E}
\newcommand{\Z}{\mathbb Z}
\newtheorem{mainthm}{Theorem}

\newtheorem{theorem}{Theorem}[section]
\newtheorem{lemma}[theorem]{Lemma}
\newtheorem{proposition}[theorem]{Proposition}
\newtheorem{corollary}[theorem]{Corollary}
\theoremstyle{remark}
\newtheorem{remark}{Remark}[section]
\theoremstyle{plain}
\numberwithin{equation}{section}
\DeclareMathOperator{\Var}{Var}
\allowdisplaybreaks[2]
\begin{document}
\title{Breaking the Gaussian barrier for subset sums}
\author{Suman Chakraborty}
\address{Pijnacker, The Netherlands}
\email{contact@sumanc.com}
\date{\today}
\begin{abstract}
Suppose that the sums of $n$ integers, taken $\lfloor n/2\rfloor$ at
a time, are all distinct. How many consecutive integers are needed
to contain them? We need at least $\binom{n}{\lfloor n/2\rfloor}$,
one for each sum.
The same number arises in a classical question of Erd\H{o}s.
If $n$ positive integers have distinct subset sums, how small can the
largest of them be? Here a Gaussian approximation gives the bound
asymptotically. For all sufficiently large $n$, we improve both lower
bounds by a fixed positive proportion. These results follow from a single theorem on the overlap of unit
intervals centered at subset sums. The same method gives an explicit
improvement in the leading constant for the three-term
Erd\H{o}s--S\'ark\"ozy problem. 
\end{abstract}
\maketitle
\tableofcontents

\section{Introduction}\label{sec:introduction}

Suppose that we are given $n$ integers $b_1,\ldots,b_n$. We choose
$m=\lfloor n/2\rfloor$ of them and add them. There are $N=\binom nm$
ways of doing this. Throughout the article we write
\[
 [n]=\{1,\ldots,n\},\qquad s_b(A)=\sum_{i\in A}b_i,\quad A\subseteq[n],
\]
and refer to the $N$ sums $s_b(A)$ with $|A|=m$ as the \emph{middle sums}.

Suppose that the middle sums are all distinct. How many consecutive
integers do we need to accommodate them? We clearly need at least $N$.
Can we choose the $b_i$'s so that the middle sums are themselves $N$
consecutive integers? More generally, if we are allowed to leave out a
small proportion of the sums, can we fit the remaining ones into such
an interval?

We show that for all sufficiently large $n$, at least a fixed positive
proportion of the middle sums must lie outside \emph{every} interval
of $N$ consecutive integers. In particular, to accommodate all the sums
we need at least $(1+\delta)N$ consecutive integers for some absolute
constant $\delta>0$.

The same lower bound $N$ occurs in a problem of Erd\H{o}s in which
we consider subsets of all possible sizes. There the quantity of
interest is the largest of the integers we start with. We will see
that the two questions are special cases of a common problem about
the overlap of intervals. We first describe the two problems separately.

\subsection{Middle sums in the integers and in finite abelian groups}
\label{intro:middle}

Let us first see how the question about consecutive integers leads
to a question about sums in a group. Suppose that the $N$ distinct middle sums
lie in an interval of $N$ consecutive integers. Two distinct integers
in this interval differ by less than $N$ in absolute value. They must
therefore leave different remainders upon division by $N$. Since there
are $N$ middle sums, each of the remainders $0,\ldots,N-1$ occurs
exactly once.

We can obtain the same remainders by first reducing each $b_i$ modulo
$N$ and then forming the middle sums in $\Z/N\Z$. Thus, to rule out
such an interval, it suffices to show that two different choices of
$m$ indices give the same sum in $\Z/N\Z$. We call such a pair a
\emph{collision}. We will show that there are many collisions, even
if we replace $\Z/N\Z$ by an arbitrary finite abelian group of somewhat
larger order.

Let $G$ be a finite abelian group, written additively, and let
$y_1,\ldots,y_n$ be elements of $G$, with repetitions allowed.
The order of $G$ and the number $n$ of terms are independent. For
$A\subseteq[n]$ and $z\in G$, write
\[
 y_A=\sum_{i\in A}y_i,\qquad
 w_r(z)=\#\{A\subseteq[n]:|A|=r,\ y_A=z\}.
\]
If $w_r(z)>0$, we have $w_r(z)$ choices for the first $r$-subset
with sum $z$ and $w_r(z)-1$ choices for the second.
Thus the number of ordered pairs of distinct $r$-subsets with equal
sums is
\[
 E_r=\sum_{z\in G}w_r(z)(w_r(z)-1).
\]

\begin{mainthm}[Middle sums]\label{thm:A}
There are absolute constants $\varepsilon>0$ and $n_0$ such that, for
$n\ge n_0$ and every finite abelian group $G$,
\[
 |G|\le(1+\varepsilon)N\quad\Longrightarrow\quad E_m\ge\varepsilon N
\]
for every sequence $y_1,\ldots,y_n\in G$.
\end{mainthm}

If $|G|\ge N$, there are enough elements of $G$ to assign a different
value to each of the $N$ subsets. The point of Theorem~\ref{thm:A} is
that these values must all be obtained by adding elements of the
\emph{same} sequence. In the case $|G|=N$, we can also express the
conclusion as a lower bound on the deviation of the multiplicities
from one. Indeed, since $\sum_z w_m(z)=N$,
\[
 \sum_{z\in G}(w_m(z)-1)^2=E_m+|G|-N=E_m.
\]
Complementation sends $y_A$ to $y_{[n]}-y_A$, so $E_{n-r}=E_r$.
In particular, the two middle ranks give the same count when $n$ is odd.

Returning to the integers, suppose that an interval of $L$ consecutive
integers contains all the distinct middle sums. Reducing modulo $L$
as above, we get no collisions. Hence Theorem~\ref{thm:A} gives
$L>(1+\varepsilon)N$ for all sufficiently large $n$. We next state
the stronger assertion about intervals containing almost all the sums.

\begin{corollary}[Integer packing]\label{cor:packing}
There is an absolute $\delta>0$ such that, for all sufficiently large $n$,
if the middle sums of $b_1,\ldots,b_n\in\Z$ are distinct and $S$ is uniform
on them, then
\[
 \sup_{t\in\Z}\mathbb P\{t\le S<t+N\}\le 1-\delta,\qquad
 \Var(S)\ge(1+\delta)\frac{N^2-1}{12}.
\]
The assertions hold also for rank $n-m$.
\end{corollary}

\begin{remark}[From collisions to packing]\label{rem:collisions-packing}
Why does the assertion about almost all the sums require a further
argument? Suppose we know only that $N$ distinct integers give rise
to order $N$ collisions modulo $N$. These collisions could all come
from a single residue class. Indeed, put $k=\lceil\sqrt N\rceil$.
If one residue occurs $k$ times and the other $N-k$ integers have
different residues from each other and from the first, we have
$k(k-1)$ ordered collisions. Yet only $k-1$ residues are missing.
We can even realize these multiplicities with $N-k+1$ of the
integers in a single interval of $N$ consecutive integers, by taking
one representative of each occupied class in that interval.

There is, however, a cost to putting many integers in one residue
class. Successive integers in that class are at least $N$ apart.
In Theorem~\ref{thm:7.1} we use this observation to bound the variance
from below in terms of the collision count. The reference value
$(N^2-1)/12$ is the variance of the uniform distribution on $N$
consecutive integers. To see why the excess variance cannot be
accounted for by a vanishing fraction of distant sums, we use a fourth
moment bound for middle sums in Section~\ref{sec:packing}.
\end{remark}

\begin{remark}[The scale of the interval]\label{rem:interval-scale}
It is instructive to consider $b_i=2^{i-1}$, $1\le i\le n$. All
subset sums are distinct. A middle sum, written in binary with $n$
digits, has exactly $m$ ones. A uniformly chosen middle sum $S$ thus
corresponds to a uniformly chosen string with $m$ ones and $n-m$ zeros.

Fix $k$ and prescribe the first $k$ digits, starting with the most
significant digit. If the prescribed string contains $j$ ones, we must
place the remaining $m-j$ ones among the last $n-k$ positions. Hence
the probability of seeing this string is
\[
 \frac{\binom{n-k}{m-j}}{\binom nm}
 =\frac{(m)_j(n-m)_{k-j}}{(n)_k}\longrightarrow 2^{-k},
 \qquad (u)_r=\prod_{\ell=0}^{r-1}(u-\ell).
\]
Here we used $m/n\to1/2$. In other words, the first $k$ digits
behave asymptotically like $k$ independent fair coin tosses.

Divide $[0,1)$ into $2^k$ equal half-open intervals. The first $k$
digits specify which of these intervals contains $S/2^n$. Thus each
interval has limiting probability $2^{-k}$. Since this holds for
every fixed $k$, $S/2^n$ converges in distribution to the uniform law
on $[0,1]$.

Now consider an interval of $N$ consecutive integers. After division
by $2^n$ its length is at most $N/2^n$, which tends to zero by
Stirling's formula. For fixed $k$ and all sufficiently large $n$ it
can meet at most two of the intervals above. Consequently,
\[
 \limsup_{n\to\infty}\ \sup_{t\in\Z}\mathbb P(t\le S<t+N)
 \le 2^{1-k}.
\]
Letting $k$ tend to infinity proves that the proportion of middle
sums in any such interval tends to zero. The uniform limit describes
the distribution on the scale $2^n$. The packing question concerns
the smaller scale $N$.
\end{remark}

\smallskip
\noindent\emph{Distinct sums of pairs and $S_h$-sets.}
A natural starting point is the case of two summands. In the classical
problem of Sidon, one asks for a large set of integers
$a_1<\cdots<a_n$ in a prescribed interval for which the sums $a_i+a_j$,
$i\le j$, are all distinct. See Erd\H{o}s and Tur\'an~\cite{ET}.
Here we require distinctness only for $i<j$. In particular, an equality
$a_i+a_j=2a_k$ with $i,j,k$ distinct is allowed.

Graham and Sloane~\cite[Theorem~5]{Graham} studied, among other
questions, how small the modulus can be if the $\binom n2$ sums of
distinct pairs are to have different remainders. They showed that
the counting bound $\binom n2$ cannot be attained for $n\ge5$.
For further work on the extremal problem in cyclic groups see
Haanp\"a\"a, Huima and \"Osterg{\aa}rd~\cite{HHO}, and for finite
abelian groups see Haanp\"a\"a and \"Osterg{\aa}rd~\cite{HO}.

More generally, a set in an abelian group is called an $S_h$-set if
the sums of $h$ distinct members are all different. Following Goswami
and Mistri~\cite{Goswami}, let $v_h(n)$ be the smallest order of an
abelian group containing an $S_h$-set of size $n$. For fixed $h\ge3$,
their Corollary~1.3 gives the lower bound
$h\binom nh-O_h(n^{h-1})$ for the order of a \emph{cyclic} group
containing such a set. What happens when $h$ grows with $n$?
At $h=m$, the error term in their Theorem~1.2 already contains
$h(h-1)\binom n{h-1}$, which exceeds the main term $h\binom nh$ for
large $n$. In this range Theorem~\ref{thm:A} gives
\[
 v_m(n)>(1+\varepsilon)\binom nm .
\]
In particular, for large $n$ one cannot represent every element of
a finite abelian group uniquely as a sum of exactly $m$ distinct
members of an $n$-element set. This addresses the middle ranks in
Question~12 of Bajnok, Berson and Just~\cite{Bajnok}.

There is a useful reason to single out the middle rank. Suppose two
different subsets of the same size have equal sums. Cancel the indices
they have in common. This leaves two disjoint sets of the same size
$j$, say, with $1\le j\le m$. We can add the same $m-j$ indices to
each set, since $n-2j\ge m-j$. Thus distinctness of the middle sums
is equivalent to distinctness of the sums \emph{within each rank}.
For integers this is the pseudo-sum-distinct condition discussed by
Borwein and Mossinghoff~\cite{Borwein}.

The same cancellation explains the connection with constant weight
codes~\cite{GSCodes,Brouwer}. Suppose that $y_1,\ldots,y_n$ are
pairwise distinct and form an $S_h$-set with $h\le n/2$. Group the
subsets of a given size according to their sum.
Two different subsets in the same class must differ in at least
$2h+2$ positions. Otherwise cancellation would leave two disjoint
$j$-sets with $j\le h$, which we could enlarge to obtain a collision
of $h$-sets. The indicator vectors in each class therefore form a
binary code of constant weight and minimum distance at least $2h+2$.

\subsection{The Erd\H{o}s distinct sums problem}\label{intro:erdos}

Let us now require that the sums of \emph{any} two distinct subsets
be different, even when the subsets have different sizes. For a
discussion of this problem modulo an integer see Cambie, Gao, Kim and
Liu~\cite{Cambie}. For positive integers the classical question of
Erd\H{o}s concerns the quantity
\[
 f(n)=\min\bigl\{\max A:A\subseteq\Z_{>0},\ |A|=n,\ 
                  A\text{ has distinct subset sums}\bigr\}.
\]
The powers of two give $f(n)\le 2^{n-1}$. On the other hand, if
the largest element is $M$, all $2^n$ subset sums lie between $0$
and $nM$. Counting gives only $M\ge(2^n-1)/n$.

Erd\H{o}s and Moser observed that one can do better by asking where
\emph{most} of the sums lie~\cite[Section~6]{Erdos56}. Write
$A=\{a_1,\ldots,a_n\}$ and let $S$ be the sum of a uniformly chosen
subset. Each $a_i$ is included independently with probability $1/2$.
Consequently,
\[
 \Var(S)=\frac14\sum_{i=1}^n a_i^2\le\frac{nM^2}{4}.
\]
By Chebyshev's inequality, an interval of length $2M\sqrt n$ about
the mean contains at least three quarters of the sums. Counting the
integers in this shorter interval gives $M\gg 2^n/\sqrt n$.

The constant in this lower bound was studied by Guy~\cite{Guy},
Elkies~\cite{Elkies}, Bae~\cite{Bae} and Aliev~\cite{Aliev}, among
others. Dubroff, Fox and Xu~\cite{DFX} gave two short proofs of the
asymptotic bound with constant $\sqrt{2/\pi}$, previously obtained in
unpublished work of Elkies and Gleason. Their proof via Harper's
isoperimetric inequality~\cite{Harper} gives, for every $n$,
\[
 f(n)\ge\binom n{\lfloor n/2\rfloor}
       =\left(\sqrt{2/\pi}+o(1)\right)\frac{2^n}{\sqrt n}.
\]
Thus the same number that counts the middle sums gives a lower
bound on the largest summand when all subset sums are distinct.

Costa and Della Fiore~\cite{Costa} obtained a stronger finite bound
by ordering the vertices of the discrete cube by their subset sums.
Two vertices joined by an edge correspond to subsets differing in
one element. Their sums differ by at most $M$, so their positions in
this ordering differ by at most $M$ as well. This allows one to use
the bandwidth of the cube. Hasratyan and Ruszink\'o~\cite{Hasratyan}
also sharpened the central binomial bound for odd $n$. Both refinements
leave the leading constant unchanged.

On the construction side, Erd\H{o}s conjectured that $f(n)\gg 2^n$.
Bohman~\cite{BohmanCG} proved that the sets constructed by Conway
and Guy have distinct subset sums. He later obtained
$f(n)<0.22002\cdot 2^n$ for large $n$~\cite{Bohman}.
A disproof of the conjecture was found in the FrontierMath
Erd\H{o}s benchmark~\cite{Frontier,Lean}. Alexeev's construction
gives $f(n)=O(2^n/n^{1/3})$~\cite{Alexeev}.

\smallskip
\noindent\emph{The Gaussian bound.}
Let us recall the probabilistic proof of Dubroff, Fox and Xu.
Let $a_1,\ldots,a_n$ be real numbers. We say their
subset sums are \emph{$1$-separated} if
$|s_a(A)-s_a(B)|\ge1$ for any two distinct subsets $A,B$ of $[n]$.
For integers this is precisely the distinctness condition. The
bandwidth argument also applies in this setting~\cite[Proposition~1.2]{Notik}.

Assume $1$-separation and let $S$ again be the sum of a uniformly
chosen subset. Write $M=\max_i|a_i|$ and $L_0=(\sum_i a_i^2)^{1/2}$.
Choose a subsequence along which $\sqrt n M/2^n$ tends to its lower
limit. Since $0<M/L_0\le1$, we can pass to a further subsequence
along which $M/L_0$ converges.

Suppose first that $M/L_0\to0$. Then by the central limit theorem
$(S-\E S)/L_0$ converges in law to a centered Gaussian of variance
$1/4$. We will use the notation
\[
 c=\sqrt{2/\pi},\qquad p(x)=e^{-2x^2},
\]
so the density of this Gaussian is $cp(x)$. By separation, an
interval of length $2rL_0$ contains at most $2rL_0+1$ sums.
For the interval about the mean this gives, for each fixed $r>0$,
\[
 \int_{-r}^r cp(x)\,dx
   =\lim_{n\to\infty}\mathbb P(|S-\E S|\le rL_0)
   \le \liminf_{n\to\infty}\frac{2rL_0+1}{2^n}.
\]
Dividing by $2r$ and then letting $r$ decrease to zero gives
$\liminf L_0/2^n\ge c$. Since $L_0\le\sqrt n M$, this gives the
desired lower bound on $M$. If $M/L_0$ stays bounded away from zero,
a variance estimate gives a stronger bound, as we explain in
Section~\ref{sec:realcase}.

Why does this argument stop at $c$?
The average of a Gaussian density over any interval is at most its
value at the origin. By taking shorter intervals about the mean we
can bring the lower bound arbitrarily close to $c$. No choice of
interval in this argument gives a larger constant. Our next result
shows that we can go beyond $c$.

\begin{mainthm}[Separated subset sums]\label{thm:B}
There are absolute constants $\eta>0$ and $n_1$ such that for every
$n\ge n_1$ and every real sequence $a_1,\ldots,a_n$ with $1$-separated
subset sums,
\[
 \max_{1\le i\le n}|a_i|
 \ \ge\ \left(\sqrt{\frac2\pi}+\eta\right)\frac{2^n}{\sqrt n}.
\]
In particular the same lower bound holds for $f(n)$.
\end{mainthm}

\subsection{The three-term Erd\H{o}s--S\'ark\"ozy problem}\label{intro:ternary}

For a finite set $A$ of positive integers, let $H(A)$ denote the set
of its subset sums, including the empty sum. How small can the
largest element of $A$ be if $|A|=n$ and $H(A)$ contains no
nonconstant three-term arithmetic progression? Denote this minimum
by $g_3(n)$. Erd\H{o}s and S\'ark\"ozy~\cite[Section~3]{ES} asked the
question for nonempty subset sums.

The two conventions are equivalent here. Put $T=\sum_{a\in A}a$.
A nonconstant progression containing zero has the form $0,t,2t$
with $t>0$. If $2t<T$, taking complements gives the nonempty subset
sums $T-2t,T-t,T$. If $2t=T$, a subset of sum $t$ is nonempty and
proper. Thus $A$ has at least two elements. Choose $a\in A$ with
$a\ne t$. Then $a,t,T-a$ form a nonconstant progression of nonempty
subset sums.

Why does this problem lead to sums with three possible choices of
coefficient? Write $A=\{a_1,\ldots,a_n\}$. If $x,y,z\in H(A)$ form
a nonconstant progression, then $x+z=2y$. On the left each $a_i$
can occur zero, one or two times. On the right each occurs zero or
two times. The coefficient vectors must differ, since equality in
every coordinate would force $x=y=z$. Thus we have two different
representations of the same integer in the form
\[
 \sum_{i=1}^n u_i a_i,\qquad u_i\in\{0,1,2\}.
\]
The converse is the useful implication for lower bounds. Erd\H{o}s
and S\'ark\"ozy used it in the proof of their Theorem~4. We recall
the equivalence in Appendix~\ref{ng:section}, following
Korsky~\cite[Proposition~4.1]{Korsky}.

If $H(A)$ contains no such progression, the $3^n$ ternary sums are
therefore distinct. Since they lie between $0$ and $2n\max A$, we
obtain $3^n\le 2n g_3(n)+1$ by taking a minimizing set. Conversely,
the first $n$ powers of three, starting with $1$, give $g_3(n)\le
3^{n-1}$. Erd\H{o}s and S\'ark\"ozy asked whether $g_3(n)\gg 3^n$.
Costa~\cite{CostaES} answered this question negatively and obtained
$g_3(n)=O(3^n/n^{1/3})$ by adapting Alexeev's construction. See also
Vazquez~\cite{Vazquez} for a construction with general digits.

On the lower-bound side, Dutta's estimate for sums with bounded
coefficients~\cite[Theorem~4.2]{Dutta} gives $g_3(n)\gg 3^n/\sqrt n$.
Using the bandwidth of the ternary grid
$\{0,1,2\}^n$~\cite{Billera}, Korsky~\cite[Theorem~1.1]{Korsky}
obtained the leading constant $\sqrt3/(2\sqrt\pi)$.
In Theorem~\ref{ng:thm} we give explicit improvements in both the
binary and the ternary problems. With $\kappa=2^{-2^{3074}}$, we
can take $\eta=\kappa$ in Theorem~\ref{thm:B}, and for all sufficiently
large $n$ we have
\[
 g_3(n)\ge
 \left(\frac{\sqrt3}{2\sqrt\pi}+\sqrt{\frac38}\,\kappa\right)
 \frac{3^n}{\sqrt n}.
\]
The starting values of $n$ and the constant $\varepsilon$ in
Theorem~\ref{thm:A} remain unspecified.

\subsection{A common overlap principle}\label{intro:principle}

Why does $\binom nm$ appear in both of our first two problems?
In one we counted subsets of a given size. In the other we estimated
the probability that a random subset sum lies near its mean.
To see the connection, let us record two pieces of information about
each subset.

Give the $i$th index a real weight $a_i\in[1,M]$ and a label $y_i$
in a finite abelian group $G$. Draw a copy of the real line for each
element of $G$. To a subset $A$ associate the unit interval centered
at $\sum_{i\in A}a_i$ on the line labeled by $\sum_{i\in A}y_i$.
Choose $A$ uniformly from the $2^n$ subsets and then choose a point
uniformly from its interval. Let $\alpha$ be the expected number of
\emph{other} intervals covering the chosen point.

We deduce the following bound from Theorem~\ref{thm:C} (see Corollary~\ref{cor:bounded}).
For some absolute $\varepsilon>0$ and all sufficiently large $n$,
\[
 M|G|\le (1+\varepsilon)\binom nm
 \quad\Longrightarrow\quad \alpha\ge\varepsilon .
\]
Thus we can allow more room on each line or increase the number of
lines. The same bound on their product applies in either case.

\smallskip
\noindent\emph{A single line.}
If $G$ is trivial, two intervals overlap in positive length precisely
when their centers are less than one unit apart. Thus $1$-separation
gives $\alpha=0$, forcing $M>(1+\varepsilon)N$. This already gives
the improvement for positive integers. Section~\ref{sec:realcase}
derives Theorem~\ref{thm:B} for arbitrary real summands.

\smallskip
\noindent\emph{All weights equal to one.}
Now the center of the interval associated with $A$ is $|A|$.
Intervals at different ranks can meet only at an endpoint. At the
same rank two intervals coincide precisely when their labels agree.
Consequently,
\[
 \alpha=2^{-n}\sum_{r=0}^n E_r.
\]
We have so far obtained a lower bound on an average over all ranks.
Why should this give a bound at the middle rank? If we cancel the
common indices in a collision, we are left with two disjoint sets
$U,V$ of equal size. The same exchange of $U$ for $V$ produces a
collision for \emph{every} subset containing $U$ and avoiding $V$.
In Lemma~\ref{lem:middlemax} we show that among all ranks the
probability of allowing this exchange is largest at the middle
rank. Summing over the exchanges gives $E_m/N\ge\alpha$.

\subsection{Ideas behind the proof}\label{intro:ideas}

Let us return to the experiment of Section~\ref{intro:principle}.
Choose a subset $A$ uniformly from the $2^n$ subsets of $[n]$ and
then choose a point uniformly from the interval associated with $A$.
The coordinates of this point are
\[
 S=\sum_{i\in A}a_i+U,\qquad Y=\sum_{i\in A}y_i,
\]
where $U$ is uniform on $[-1/2,1/2]$, independently of $A$.
In the Gaussian argument of Section~\ref{intro:erdos} we asked how
likely a random sum was to lie close to its mean. In proving
Theorem~\ref{thm:C} we will also ask the question in the other
direction. Given the point $(S,Y)$, how much can we tell about the
subset $A$?

\smallskip
\noindent\emph{What would equality in the Gaussian bound mean?}
Each index belongs to $A$ independently with probability $1/2$. Thus
\[
 \Var(S)=\frac14\sum_{i=1}^n a_i^2+\frac1{12}.
\]
It is convenient to put
\[
 L=\left(\sum_{i=1}^n a_i^2+\frac13\right)^{1/2},\qquad
 X=\frac{S-\E S}{L},\qquad h_i=\frac{a_i}{L}.
\]
Then $X$ has variance $1/4$, as in Section~\ref{intro:erdos}, and
adding $i$ to a subset increases the real coordinate on this scale
by $h_i$.

How much probability can we put in the strip $[-r,r]\times G$?
Write $q=|G|$ and let $\mu$ denote length averaged over the $q$
lines. Thus the strip has measure $2r$. Each rescaled interval has
length $1/L$ on one line and hence measure $1/(qL)$. Since we choose
it with probability $2^{-n}$, its contribution to the density of
$(X,Y)$ with respect to $\mu$ is
\[
 D=\frac{qL}{2^n}.
\]
If $K$ intervals cover a point, the density $f$ there is $DK$.

Recall that $\alpha$ is the expected number of \emph{other} intervals
covering our point. In particular, the probability of being covered
more than once is at most $\alpha$. On the part of the strip covered
exactly once the density is $D$. It follows that
\[
 \mathbb P(|X|\le r)\le 2rD+\alpha .
\]
Suppose now that Theorem~\ref{thm:C} fails. By its formulation in
Section~\ref{sec:overlap} we can find a sequence along which
\[
 L\to\infty,\qquad \max_{i\le n}h_i\to0,\qquad
 \alpha\to0,\qquad \limsup D\le c,\qquad c=\sqrt{2/\pi}.
\]
The central limit theorem gives convergence of $X$ to the Gaussian
with density $cp(x)$, where $p(x)=e^{-2x^2}$. Dividing the strip
bound by $2r$, letting $n$ tend to infinity and then letting $r$
decrease to zero gives $\liminf D\ge c$. Thus $D\to c$. We have
come up against the same Gaussian bound as before.

\smallskip
\noindent\emph{What information does the Gaussian approximation lose?}
With probability at least $1-\alpha$ there is a unique interval
containing $(X,Y)$. Knowing the point then tells us which interval
we chose, and hence the \emph{entire} subset $A$. Let us try to use
just one bit of this information. Fix $i$ and ask whether $i\in A$.

The conditional law of $X$ given $i\in A$ is a translate by $h_i$
of its law given $i\notin A$. Since $h_i\to0$, both conditional laws
have the same Gaussian limit. How can we then hope to distinguish
the two cases, particularly when there is only one line?

There is no contradiction here. Weak convergence tells us the
limiting probability of each \emph{fixed} interval. To decide whether
$i\in A$ on a single line, we can check whether $X$ lies in the union
of the intervals corresponding to subsets containing $i$. This test
is exact at points covered once, but the union changes with $n$.

To distinguish the two cases, give the subset sign $\epsilon_i=1$
if $i\in A$ and $\epsilon_i=-1$ otherwise. We call this
\emph{marking} the $i$th coordinate. Count each interval with its
sign to obtain a signed density $f_i$. Wherever just one interval
covers the point we have $|f_i|=f$, and everywhere $|f_i|\le f$
(Section~\ref{sec:mark}). In particular,
\[
 \int |f_i|\,d\mu\ge 1-\alpha .
\]
Where can we see this large contribution in the Fourier transform?

Pair each subset omitting $i$ with the one obtained by adjoining
$i$. In $\E e^{\mathrm itX}$ we average the two contributions,
whereas in $\E[\epsilon_i e^{\mathrm itX}]$ we take half their
difference. The corresponding change in the $i$th factor is
\[
 \frac{e^{\mathrm ith_i/2}+e^{-\mathrm ith_i/2}}2
 =\cos(th_i/2)
 \quad\longmapsto\quad
 \frac{e^{\mathrm ith_i/2}-e^{-\mathrm ith_i/2}}2
 =\mathrm i\sin(th_i/2).
\]
At any fixed $t$ the new factor tends to zero. At a zero of the
old factor it has modulus one. These are precisely the frequencies
at which the two contributions used to cancel.

Multiplying by a sign and averaging gives a first-order
Fourier--Walsh coefficient~\cite[Section~1.4]{ODonnell}. For a related
sine and cosine product for binary digits see
Bourgain~\cite[eq.~(1.2)]{Bourgain}. For Fourier approaches to the
distinct sums problem see Elkies~\cite{Elkies} and
Steinerberger~\cite{Steinerberger}.

\smallskip
\noindent\emph{What can we learn at a zero?}
There are two points to keep in mind. First, we want to retain the
label $Y$, since it tells us on which line our point lies. We do
this by including a character $\chi(Y)$ in the expectation. Writing
$\chi(y_i)=e^{\mathrm i\theta_{\chi i}}$, we see that the effect is
simply to replace $th_i$ by $th_i+\theta_{\chi i}$ in the preceding
calculation, up to a constant phase. We denote the unmarked cosine
product by $P_\chi(t)$. It includes the contribution of $U$, which
we write as a product of cosines using the independent binary digits
of $U+1/2$ (Section~\ref{sec:finite}).

Second, even if marking removes the cancellation in one factor,
some other factor may vanish at the same frequency. We therefore
look at the marked product in a neighborhood of each zero. We want
to compare the density near the mean with the density a little way
from it. We choose a test function for each location. Their Fourier
transforms give us two local averages of the marked product about
the \emph{same} zero. We multiply one average by the complex conjugate
of the other and sum over the zeros of the $i$th cosine
(Section~\ref{sec:sampling}).

These zeros are spaced $2\pi/h_i$ apart. By Fourier series,
summing over the zeros and then over the characters amounts to
comparing the signed density at points
\[
 (x,y)\quad\text{and}\quad (x+kh_i,y+ky_i),\qquad k\in\Z
\]
(see~\eqref{eq:3.5}). The two averages allow us to test the density
at the two points separately. Suppose the covering numbers there
are $a$ and $b$. If each is either zero or one, then $ab\le a$.
For arbitrary nonnegative integers we still have
\[
 ab\le a+\tfrac12a(a-1)+\tfrac12b(b-1),
\]
since twice the difference between the right and left sides is
$(a-b)(a-b+1)$. The extra terms count pairs of coverings. Once
we integrate, their contribution tends to zero with $\alpha$.

Thus we keep the density at the first point. If both tests are
nonnegative and have integral one, the limiting comparison is bounded
in absolute value by the average of $p$ against the first test alone
(Lemma~\ref{lem:3.3}). We will see why this matters at the end.

\smallskip
\noindent\emph{How do we follow the zeros as they move away?}
Consider for a moment the trivial character. The first positive
zero of the $i$th cosine is $\pi/h_i$, which tends to infinity.
On every bounded interval we see the product converge to
$e^{-t^2/8}$ and all the zeros disappear from view. To study
the product near its zeros we must allow the origin to move.

Where should we put the new origin? On expanding the product of
the two averages we encounter pairs of values of $P_\chi$. Away
from its zeros we can write
\[
 P_\chi(t)P_\chi(t+s)
 =P_\chi(t)^2\,\frac{P_\chi(t+s)}{P_\chi(t)} .
\]
This suggests choosing the character $\chi$ and the origin $t$
jointly with probability proportional to $P_\chi(t)^2\,dt$ and
studying the random function
\[
 F_n(z)=\frac{P_\chi(t+z)}{P_\chi(t)} .
\]
The denominator is nonzero with probability one.
Lemma~\ref{lem:4.1} shows that along a subsequence we obtain in the
limit a random entire function $F$ with real zeros. Those zeros
which escape to infinity even after the change of origin contribute
a Gaussian factor $e^{-\gamma z^2/8}$ to the limiting product.

What can we say about a typical limiting function? Put
$g=F/\|F\|_2$, with the norm taken on the real line. In summing
over the zeros we will need cancellation between the positive and
negative parts of $g$. We will see that, whenever there are zeros,
these two parts have equal integrals almost surely.

The key is to compute $\E F(s)$ in two ways. For the finite problem,
write $\E_n$ for expectation over the choice of $(\chi,t)$. The
preceding identity and Plancherel's theorem give
\[
 \E_n F_n(s)=\frac{\int e^{\mathrm isx} f(x,y)^2\,d\mu(x,y)}
                   {\int f^2\,d\mu}.
\]
Why should we know anything about the distribution with density
proportional to $f^2$? At a point covered once, $f^2=Df$. In fact,
$f^2-Df\ge0$ everywhere and its integral is $D\alpha$, by
\eqref{eq:3.2}. Thus we get the same Gaussian limit as for $f$
(Lemma~\ref{lem:3.1}). Since $\E_n|F_n(s)|^2=1$ by translation,
the means pass to the limit and $\E F(s)=e^{-s^2/8}$.

In the limiting problem we can choose a fresh origin $a$ with
density $g(a)^2$ and replace $F$ by $F(a+\cdot)/F(a)$ without
changing its law (Lemma~\ref{lem:4.2}). Averaging first over $a$
now gives the second expression for the same mean. Equating the
two, we obtain
\[
 \E\int_{\R}g(a)g(a+s)\,da=e^{-s^2/8}
 \qquad\text{(Proposition~\ref{prop:4.3}).}
\]
Thus we know, on average, how much $g$ overlaps with a translate
of itself.

One part of the law of $F$ is already familiar. The trivial character
at bounded frequencies gives translates of a Gaussian, normalized
to take the value one at the origin. These functions have no zeros.
How much of the last identity do they account for?

Taking Fourier transforms gives $\E|\widehat g(x)|^2=2\pi c\,p(x)$
for almost every $x$. The Gaussian functions alone contribute
$2\pi c\,p(x)^2$. The difference tends to zero as $x\to0$, since
$p(0)=1$. On the rest of the law we are averaging a nonnegative
quantity. By continuity of $\widehat g$ and Fatou's lemma we obtain
the desired cancellation (Lemma~\ref{lem:4.4}),
\[
 \widehat g(0)=\int_{\R}g(s)\,ds=0
 \qquad\text{almost surely on the remainder.}
\]

\smallskip
\noindent\emph{How can we sum over all the zeros?}
A cosine vanishes linearly at each of its zeros. Near such a
zero the corresponding sine is close to $1$ or $-1$. Thus replacing
the cosine by the sine amounts, up to a factor, to dividing out one
linear term. In the limit, a zero $b$ gives rise to the function
\[
 q_b(s)=\frac{g(s)}{s-b}.
\]
The singularity at $b$ is removable. The difficulty is to estimate
the contributions of \emph{all} the zeros together, in a way that
allows us to take expectations.

For instance, we need to sum $\big|\int q_b\big|$ over $b$.
On the remainder we have $\int g=0$, so we can write
\[
 \int_{\R} q_b(s)\,ds
 =\int_{\R}g(s)\left(\frac1{s-b}+\frac1b\right)ds
 =\int_{\R}\frac{s g(s)}{b(s-b)}\,ds .
\]
For $|s|\le |b|/2$ the last integrand is bounded in absolute value
by $2|s g(s)|/b^2$, and $\sum_b b^{-2}<\infty$ by Lemma~\ref{lem:4.1}.
To exploit this gain we need to know where the mass of $g$ lies.

The mass may lie in two widely separated regions. Why do two
centers suffice? In Lemma~\ref{lem:5.1} we associate to each
candidate center a vector of squared norm at most $5/8$, with one
coordinate for each zero of $F$. The escaping zeros contribute
a common extra coordinate $\sqrt\gamma/2$. Well-separated centers
give nearly orthogonal vectors, so the squared norm of the sum
of three would be less than $9/4$. Yet the common coordinate
alone contributes $9\gamma/4\ge9/4$.

On the remainder the integrals of $g$ over the two regions add up
to zero, although neither need vanish. We use this cancellation
twice in Lemma~\ref{lem:6.3}. It allows us to sum $\big|\int q_b\big|$
over the zeros and to control how fast $\widehat g(x)$ tends to zero
as $x\to0$, even when the two centers are far apart.

\smallskip
\noindent\emph{Where does the strict improvement come from?}
We return to the two averages about the same zero $b$. In the
limit we compare two values of
\[
 M_b(x)=\int_{\R} e^{-\mathrm ix(s-b)}\,\frac{g(s)}{s-b}\,ds .
\]
Summing $M_b(x)\overline{M_b(y)}$ over the zeros and taking
expectations gives, up to normalization, the function $C(x,y)$ of
Section~\ref{sec:kernel}. How fast does the real part of $C(x,0)$
decrease as $x$ moves away from zero?

Lemma~\ref{lem:6.1} gives $C(0,0)=1$. We first pass to the limit
in the comparison of Lemma~\ref{lem:3.3} for fixed tests. We then
concentrate the tests near $x$ and $0$, respectively, to get
\[
 |C(x,0)|\le p(x)=e^{-2x^2}
 \qquad\text{(Proposition~\ref{prop:6.2}).}
\]
Here we see the advantage of retaining the density at just the
first point. Applying Cauchy--Schwarz to the two diagonal estimates
would only give $\sqrt{p(x)p(0)}=e^{-x^2}$. The factor of two in
the exponent is crucial. We have obtained
\[
 1-\operatorname{Re}C(x,0)\ge 1-e^{-2x^2}=2x^2+O(x^4).
\]

We can also compute the coefficient directly from the zeros.
Centering both averages at $b$ gives the phase $e^{-\mathrm ix(s-b)}$.
Differentiating it cancels the denominator $s-b$, giving
\[
 M_b'(x)=-\mathrm i e^{\mathrm ixb}\widehat g(x).
\]
On the remainder $\widehat g(0)=0$, so the linear term vanishes.
The calculation in Section~\ref{sec:coef} gives
\[
 1-\operatorname{Re}C(x,0)=\beta x^2+o(x^2),
 \qquad \beta<2.
\]
Why is the inequality strict? Recall the factor $e^{-\gamma z^2/8}$
of $F$. By~\eqref{eq:6.8} and~\eqref{eq:6.9}, $\beta$ is a weighted
average of $\gamma$ on the remainder. The weights are proportional
to the square of the first moment $\int_\R s g(s)\,ds$ and have
total mass one. By Lemma~\ref{lem:4.5}, $\gamma<2$ almost surely on
the remainder. Hence $\beta<2$, contradicting the lower bound and
proving Theorem~\ref{thm:C}.

\subsection{A note to the reader}\label{intro:reading}

Sections~\ref{sec:overlap}--\ref{sec:kernel} give the proofs of
Theorems~\ref{thm:A}, \ref{thm:B} and~\ref{thm:C}. The proof of Corollary 1.1 in Section 7 uses Theorem A and the elementary spacing estimate in Lemma 2.3 and can be read independently of the analytic argument.

Once the qualitative proof was in place, I used ChatGPT to help
derive the explicit improvements in Appendix~\ref{ng:section}.
I recommend reading the qualitative proof first. In the appendix
we only know that the integral which vanished in Lemma~\ref{lem:4.4}
is small in mean square. We compare the two bounds over a finite
collection of intervals approaching the origin and estimate the
error after averaging over the scales. These additional estimates
are needed only for the explicit bounds.

\smallskip
\noindent\emph{Notation.}
We write $u=O(v)$, $u\ll v$ or $v\gg u$ if $|u|\le C|v|$ for some
constant $C$. We write $u=o(v)$ if $u/v\to0$ in the limit under
consideration. In particular, $o(1)$ denotes a quantity tending to
zero. A subscript indicates a parameter on which the implied constant
or the rate of convergence may depend. In the proof of Theorem~\ref{thm:C}, we consider a sequence of rows
indexed by their lengths~$n$. To simplify notation, we usually
suppress the dependence on $n$, writing $L,d,D,\alpha$ for
$L_n,d_n,D_n,\alpha_n$, respectively, and $h_i$ for $h_{n,i}$.

\section{An overlap theorem and its consequences}\label{sec:overlap}

In this section we state our main result, Theorem~\ref{thm:C}, and show how a single
corollary yields Theorems~\ref{thm:A} and~\ref{thm:B}. These elementary
deductions can be read independently of the proof of
Theorem~\ref{thm:C} in Sections~\ref{sec:finite}--\ref{sec:kernel}.

Recall the construction in Section~\ref{intro:principle}. Let $G$ be
a finite abelian group of order $q$. To each $i\in[n]$ we assign a
real weight $a_i>0$ and a label $y_i\in G$. We call the sequence of
pairs $(a_i,y_i)_{i=1}^n$ a \emph{row}. For $A\subseteq[n]$, put
\[
 s_A=\sum_{i\in A}a_i,\qquad y_A=\sum_{i\in A}y_i .
\]
On the line labeled by $y_A$ we center a unit interval at $s_A$.
Thus to $A$ we associate the interval
\[
 [s_A-\tfrac12,s_A+\tfrac12]\times\{y_A\}\subseteq\R\times G.
\]

Choose $A$ uniformly from the subsets of $[n]$ and then choose a
point $(S,Y)$ uniformly from its interval. Let $\alpha$ be the
expected number of \emph{other} intervals covering this point.
Conditional on $A$, what is the probability that the interval
of $B\ne A$ covers the point? It is zero if $y_A\ne y_B$. If the
labels agree, it is the length of the intersection, since the
interval of $A$ has length one. Summing over $B$ and averaging over
$A$ gives
\begin{equation}\label{eq:2.1}
 \alpha=2^{-n}\!\!\sum_{\substack{A,B\subseteq[n],\ A\ne B\\ y_A=y_B}}
       (1-|s_A-s_B|)_+ ,
\end{equation}
where $t_+=\max(t,0)$. The sum is over ordered pairs.

We shall use the following three parameters of a row.
\begin{equation}\label{eq:2.2}
 L^2=\sum_{i=1}^n a_i^2+\tfrac13,\qquad
 d=\frac{\max(1/2,\max_i a_i)}{L},\qquad D=\frac{qL}{2^n}.
\end{equation}

\smallskip
\noindent\emph{The scale $L$.}
We can write $S=s_A+U$, where $U$ is uniform on $[-1/2,1/2]$
and independent of $A$. Thus $\Var(S)=\frac14\sum_i a_i^2+1/12=L^2/4$.
Throughout the proof we work with $X=(S-\E S)/L$, which has
variance $1/4$.

\smallskip
\noindent\emph{The largest normalized weight $d$.}
Adding or removing $i$ changes $X$ by $a_i/L$ in absolute value.
The additional $1/2$ in the definition of $d$ comes from writing
$U+1/2$ in binary. Its digits are independent fair bits with
weights $1/2,1/4,\ldots$ (Section~\ref{sec:smoothing}). Thus $d$
measures the largest change in $X$ caused by changing a single
choice, including a binary digit. When $d\to0$, the central limit
theorem applies to $X$.

\smallskip
\noindent\emph{The density $D$ contributed by one interval.}
After rescaling, each interval has length $1/L$ on one of the $q$
lines. With respect to length averaged over the lines, it has
measure $1/(qL)$. It carries probability $2^{-n}$ and hence
contributes $D$ to the density of $(X,Y)$ at each of its points.

Recall that $c=\sqrt{2/\pi}$ is the peak of the Gaussian density
of variance $1/4$.

\begin{mainthm}[Overlap]\label{thm:C}
There exists an absolute $\tau>0$ such that for every $n$, every finite
abelian group $G$ and every row of weights and labels as above,
\[
 d\le\tau,\qquad D\le c+\tau\quad\Longrightarrow\quad\alpha\ge\tau .
\]
\end{mainthm}

Equivalently, there is no sequence of rows for which
\[
 d\longrightarrow0,\qquad \alpha\longrightarrow0,\qquad
 \limsup D\le c .
\]
Indeed, if the theorem failed, we could take a counterexample for
each $\tau=1,1/2,1/3,\ldots$. Conversely, any such sequence would
eventually violate the conclusion for each fixed $\tau>0$.
The Gaussian argument of Section~\ref{intro:ideas} only gives
$D\to c$ under these assumptions. The point of Theorem~\ref{thm:C}
is to rule out this possibility.

For the applications it suffices to keep track of the largest
weight $M$ and the number $q$ of lines. We will use the following
corollary with $M=1$ for Theorem~\ref{thm:A} and with $q=1$ for
Theorem~\ref{thm:B}. As before, $m=\lfloor n/2\rfloor$ and
$N=\binom nm$.

\begin{corollary}[Bounded weights]\label{cor:bounded}
There is an absolute $\varepsilon>0$ such that for all sufficiently
large $n$ and every row with $1\le a_i\le M$ for all $i$,
\[
 qM\le(1+\varepsilon)N\quad\Longrightarrow\quad
 \alpha\ge\varepsilon .
\]
\end{corollary}

\begin{proof}
It suffices to prove the assertion with $M=\max_i a_i$. Suppose
the corollary fails. Taking $\varepsilon=1/k$ and choosing a
counterexample with $n\ge k$ for each $k$, we obtain a sequence with
$n\to\infty$ along which
\[
 qM\le(1+o(1))N,\qquad \alpha\to0.
\]
We first bound $D$ from above. Since $M\ge1$, we have
$L\le M\sqrt{n+1/3}$. By Stirling's formula,
\[
 D=\frac{qL}{2^n}
 \le(1+o(1))\frac{N\sqrt{n+1/3}}{2^n}=c+o(1).
\]
To apply Theorem~\ref{thm:C} we still need $d\to0$. Observe that
the scale $L$ cancels in the product
\[
 dD=\frac{M}{L}\,\frac{qL}{2^n}
    =\frac{qM}{2^n}=O(n^{-1/2}).
\]
It therefore suffices to show that $D$ stays bounded away from zero.

Since $\Var(X)=1/4$, Chebyshev's inequality gives
$\mathbb P(|X|\le1)\ge3/4$. The strip $[-1,1]\times G$ has measure
two, and on the part covered exactly once the density is $D$.
The probability that our point is covered more than once is at most
$\alpha$. Hence
\[
 \frac34\le\mathbb P(|X|\le1)\le 2D+\alpha .
\]
Thus $D$ stays bounded away from zero and $d\to0$, contradicting
Theorem~\ref{thm:C}.
\end{proof}

\subsection{The middle rank maximizes the average number of collisions}\label{sec:middlecase}

Take $a_i=1$ for every $i$. The center of the interval of $A$ is now
$|A|$. Intervals at different ranks can meet only at an endpoint.
At a given rank two intervals coincide if their labels agree and are
disjoint otherwise. Thus~\eqref{eq:2.1} gives
\[
 \alpha=2^{-n}\sum_{r=0}^n E_r.
\]
For $q\le(1+\varepsilon)N$ and sufficiently large $n$,
Corollary~\ref{cor:bounded} bounds $\alpha$ from below. This tells
us about collisions across all ranks. Why should we see many at
the middle rank?

Choose an $r$-subset $A$ uniformly. We call an $r$-subset $B\ne A$
a \emph{collision partner} of $A$ if $y_B=y_A$. Since $E_r$ counts
ordered pairs, the expected number of partners of $A$ is
$E_r/\binom nr$.

\begin{lemma}\label{lem:middlemax}
For every $y_1,\ldots,y_n$ in a finite abelian group and every
$0\le r\le n$,
\[
 \frac{E_r}{\binom nr}\le\frac{E_m}{\binom nm}.
\]
\end{lemma}

\begin{proof}
A collision partner $B$ of $A$ determines two disjoint sets
\[
 U=A\setminus B,\qquad V=B\setminus A .
\]
Cancelling the common indices gives $y_U=y_V$ and
$|U|=|V|=j$ for some $1\le j\le m$.

Conversely, fix an ordered pair $(U,V)$ of disjoint $j$-sets with
$y_U=y_V$. We can exchange $U$ for $V$ precisely when $A$ contains
$U$ and avoids $V$. In that case $B=(A\setminus U)\cup V$ is a
collision partner of $A$. For fixed $A$ different exchanges give
different partners, since we recover both $U$ and $V$ from $A$ and
$B$. Thus, by linearity of expectation, we need only sum the
probability of each exchange over all such ordered pairs $(U,V)$.

It suffices to compare these probabilities one exchange at a time.
If $j>\min(r,n-r)$, the exchange is impossible. Otherwise all that
remains is to choose $r-j$ indices outside $U\cup V$. Hence
\[
 \mathbb P(U\subseteq A,\ A\cap V=\varnothing)
 =\frac{\binom{n-2j}{r-j}}{\binom nr}
 =\frac{1}{(n)_{2j}}\prod_{k=0}^{j-1}(r-k)(n-r-k),
\]
where $(n)_{2j}=n(n-1)\cdots(n-2j+1)$. For each $k$ the two
factors $r-k$ and $n-r-k$ have sum $n-2k$. Their product is
largest when they are as close as possible. The same choice $r=m$
achieves this for every $k$. When $n$ is odd, $r=n-m$ does so
as well. This proves the lemma.
\end{proof}

\begin{proof}[Proof of Theorem~\ref{thm:A}]
A uniformly chosen subset has size $r$ with probability
$2^{-n}\binom nr$. Conditioning on its size and applying
Lemma~\ref{lem:middlemax}, we obtain
\[
 \alpha=\sum_{r=0}^n\frac{\binom nr}{2^n}\,
               \frac{E_r}{\binom nr}\le\frac{E_m}{N}.
\]
If $q\le(1+\varepsilon)N$, Corollary~\ref{cor:bounded} with $M=1$
gives $\alpha\ge\varepsilon$ for all sufficiently large $n$. Thus
$E_m\ge\varepsilon N$.
\end{proof}

\subsection{Separated subset sums on a single line}\label{sec:realcase}

We now take $q=1$ and allow the weights to vary. Two unit intervals
on the same line overlap in positive length precisely when their
centers are less than one unit apart. Thus $1$-separation is
equivalent to $\alpha=0$.

\begin{proof}[Proof of Theorem~\ref{thm:B}]
Let $a_1,\ldots,a_n$ be real numbers with $1$-separated subset
sums. Comparing each singleton with the empty set gives $|a_i|\ge1$.
We claim that replacing each $a_i$ by $|a_i|$ translates the entire
collection of subset sums by the same amount.

Indeed, put $J=\{i:a_i<0\}$ and reverse the choice of membership
at each index in $J$. This replaces $A$ by its symmetric difference
$A\triangle J$ with $J$, and for every $A\subseteq[n]$ we have
\[
 \sum_{i\in A\triangle J}|a_i|
 =\sum_{i\in A}a_i+\sum_{i\in J}|a_i|.
\]
As $A$ runs through all subsets, so does $A\triangle J$. The new
sums are therefore still $1$-separated.

Apply Corollary~\ref{cor:bounded} to the weights $|a_i|$ with
$M=\max_i|a_i|$. Since $q=1$ and $\alpha=0$, for all sufficiently
large $n$ we have
\[
 M>(1+\varepsilon)N
   =\big((1+\varepsilon)c+o(1)\big)\frac{2^n}{\sqrt n}.
\]
This proves the assertion, for instance with $\eta=c\varepsilon/2$.
\end{proof}

\begin{remark}[A bound in Euclidean norm]\label{rem:euclidean-norm}
When no single summand accounts for a large fraction of the variance,
Theorem~\ref{thm:C} gives a little more. There is an absolute
$\rho>0$ such that every real sequence $a=(a_1,\ldots,a_n)$ with
$1$-separated subset sums satisfies
\[
 \|a\|_\infty\le\rho\|a\|_2
 \quad\Longrightarrow\quad \|a\|_2\ge(c+\rho)2^n .
\]
Indeed, using the positive weights $|a_i|$ as above, we have
$d=\|a\|_\infty/L\le\|a\|_\infty/\|a\|_2$. If this last ratio is
at most $\tau$, then $\alpha=0$ forces $L>(c+\tau)2^n$. Thus
\[
 \|a\|_2^2=L^2-\tfrac13>(c+\tau)^2 4^n-\tfrac13
             \ge(c+\tau/2)^2 4^n
\]
for $n\ge n_0$, say. Choose $\rho\le\tau/2$ with $\rho^{-2}\ge n_0$.
Since $\|a\|_\infty/\|a\|_2\ge1/\sqrt n$, the hypothesis itself
ensures $n\ge n_0$.
\end{remark}

What if one summand does account for a positive fraction of the
variance? In this case even the elementary spacing estimate below
gives a stronger bound on the largest summand. We record the estimate
about an arbitrary center for use in Section~\ref{sec:packing}
and Appendix~\ref{ng:section}.

\begin{lemma}[Spacing and variance]\label{lem:spacing}
Let $W$ be uniform on $r\ge1$ real numbers $x_1<\cdots<x_r$ with
successive gaps at least $h>0$. For every $u\in\R$,
\[
 \E(W-u)^2\ge\Var(W)\ge\frac{h^2(r^2-1)}{12}.
\]
Equality throughout holds precisely when $u=\E W$ and all
successive gaps equal $h$.
\end{lemma}

\begin{proof}
The first inequality follows from
$\E(W-u)^2=\Var(W)+(\E W-u)^2$. For the second, take an independent
copy $W'$ of $W$. Since $\E(W-W')^2=2\Var(W)$ and
$x_j-x_i\ge h(j-i)$ for $i<j$, we have
\[
 \Var(W)=\frac{1}{r^2}\sum_{i<j}(x_j-x_i)^2
 \ge \frac{h^2}{r^2}\sum_{i<j}(j-i)^2
 =\frac{h^2(r^2-1)}{12}.
\]
The last equality uses the variance of the uniform distribution
on $[r]$. Equality in the comparison holds precisely when every
gap is $h$.
\end{proof}

For a uniformly chosen subset sum of $a_1,\ldots,a_n$ under the
hypotheses of Theorem~\ref{thm:B}, we have $r=2^n$ and may take $h=1$.
Consequently,
\[
 \frac14\|a\|_2^2\ge\frac{4^n-1}{12}.
\]
In particular, if $\|a\|_\infty/\|a\|_2$ stays bounded away from zero,
then $\|a\|_\infty\gg 2^n$, as claimed in Section~\ref{intro:erdos}.

\section{The interval density and a Fourier comparison}\label{sec:finite}

We now turn to the proof of Theorem~\ref{thm:C}. Throughout
Sections~\ref{sec:finite}--\ref{sec:kernel} we argue by contradiction.
Suppose that there is a sequence of rows for which
\begin{equation}\label{eq:3.1}
 d\longrightarrow0,\qquad \alpha\longrightarrow0,\qquad
 \limsup D\le c .
\end{equation}
By~\eqref{eq:2.2}, $1\le(n+4/3)d^2$, so the lengths of the rows
tend to infinity. Passing to a subsequence if necessary, we index
the rows by their lengths $n$. The group, the labels and the
weights may all vary with $n$.

We first describe two ways of sampling a point from the intervals
of Section~\ref{sec:overlap}. The real coordinate has the same
Gaussian limit in both cases. How much does the point still tell
us about the subset we chose? By keeping track of a single sign
we obtain the main result of this section, Lemma~\ref{lem:3.3}.
It compares two local averages of a Fourier transform. In
Section~\ref{sec:kernel} this comparison will give the bound
$|C(x,0)|\le e^{-2x^2}$ for the kernel introduced in
Section~\ref{intro:ideas}.

\subsection{Two ways of sampling a point}\label{sec:smoothing}

\noindent\emph{Choosing one interval.}
As before, choose $A$ uniformly from the subsets of $[n]$.
After centering and rescaling, we choose $(X,Y)$ uniformly from
\[
 I_A=L^{-1}\big(s_A-\tfrac12s_{[n]}+[-1/2,1/2]\big)\times\{y_A\}.
\]
It is convenient to use independent signs for both choices.
Let $(\epsilon_i)_{i\ge1}$ be independent uniform signs. We take
$A=\{i\in[n]:\epsilon_i=1\}$. The remaining signs determine the
position of the point in the interval. The random variable $U$ of
Section~\ref{sec:overlap} can be realized as
\[
 U_0=\frac12\sum_{j\ge1}2^{-j}\epsilon_{n+j},
\]
which is uniform on $[-1/2,1/2]$, since the binary digits of $U_0+1/2$
are independent fair bits.

Append $(a_{n+j},y_{n+j})=(2^{-j},0)$ for $j\ge1$, keeping the
original value of $L$, and put $h_i=a_i/L$. We can now write
\[
 X=\frac{s_A-\frac12s_{[n]}+U_0}{L}
   =\frac12\sum_{i\ge1}h_i\epsilon_i,\qquad Y=y_A .
\]
Unless otherwise specified, sums and products over $i$ include the
appended coordinates. Since $\sum_{j\ge1}4^{-j}=1/3$, we have
\[
 \sum_i h_i^2=1,\qquad \sup_i h_i=d,\qquad \E X^2=\tfrac14 .
\]
Also $\sum_i h_i<\infty$ for each fixed row.

Write $\mu$ for length averaged over the $q$ lines, so that
\[
 \int u\,d\mu=\frac1q\sum_{y\in G}\int_{\R}u(x,y)\,dx .
\]
Let $K(z)$ be the number of intervals $I_A$ containing $z=(x,y)$.
We count one interval for each subset, even when several coincide.
Each has measure $1/(qL)$ and is chosen with probability $2^{-n}$.
Hence the density of $(X,Y)$ with respect to $\mu$ is $f(z)=DK(z)$.
We disregard interval endpoints throughout.

\smallskip
\noindent\emph{Choosing two intervals.}
When we apply Plancherel's theorem in Section~\ref{sec:translates},
we will encounter a probability density proportional to $f^2$.
How do we sample a point with this density? A point covered by
$K$ intervals belongs to $K^2$ ordered pairs of intervals, counting
also the diagonal pairs.
This suggests choosing an ordered pair $(A,B)$ with probability
proportional to $\mu(I_A\cap I_B)$ and then choosing a point
$(\widetilde X,\widetilde Y)$ uniformly from the intersection.

To check this, put $Z=\int f^2\,d\mu$. The sum of the weights of
all pairs is $\int K^2\,d\mu=Z/D^2$. Thus the joint probability of
choosing $(A,B)$ and a point in $dz$ is
\[
 \frac{D^2}{Z}\,\mathbf1_{I_A\cap I_B}(z)\,d\mu(z).
\]
Summing over the pairs gives the desired density $f^2/Z$.

How often do we choose the same subset twice? Under the first
sampling procedure $\E[K(X,Y)-1]=\alpha$. Since $f=DK$, we obtain
\begin{equation}\label{eq:3.2}
 R:=f(f-D)=D^2K(K-1)\ge0,\qquad
 \int R\,d\mu=D\alpha,\qquad Z=D(1+\alpha).
\end{equation}
In the second procedure the diagonal pairs contribute $D^2K/Z=Df/Z$
to the density. In other words,
\[
 \mathbb P(A=B)=\frac{1}{1+\alpha},\qquad
 \frac{f^2}{Z}=\frac{1}{1+\alpha}f+\frac RZ .
\]
Conditional on $A=B$ we recover exactly the first experiment. The
probability of choosing distinct subsets is $\alpha/(1+\alpha)$.

\begin{lemma}\label{lem:3.1}
Along~\eqref{eq:3.1}, $D\to c$ and $Z\to c$. Both $X$ and
$\widetilde X$ converge in distribution to the Gaussian with
density $cp(x)$, where $p(x)=e^{-2x^2}$.
\end{lemma}

\begin{proof}
For fixed $t$ and sufficiently large $n$, all the cosines below are
positive. Independence gives
\[
 \log\E e^{\mathrm itX}=\sum_i\log\cos(h_it/2)
 =-\frac{t^2}{8}+O_t\Big(\sum_i h_i^4\Big).
\]
Since $\sum_i h_i^4\le d^2$, this proves the Gaussian limit for $X$.
The same limit holds for $\widetilde X$, since the probability of
choosing distinct subsets tends to zero.

For $r>0$, the strip $[-r,r]\times G$ has measure $2r$. On its
singly covered part the density is $D$, and the probability that
$(X,Y)$ is covered more than once is at most $\alpha$. Hence
\[
 \mathbb P(|X|\le r)\le 2rD+\alpha,\qquad
 \liminf_n D\ge\frac1{2r}\int_{-r}^r cp(x)\,dx .
\]
Letting $r\downarrow0$ and using~\eqref{eq:3.1} gives $D\to c$.
Now~\eqref{eq:3.2} gives $Z\to c$.
\end{proof}

Weak convergence alone does not give convergence of second moments.
Could the rare pairs with $A\ne B$ put enough mass far from the
origin to change the second moment? We can answer this question by
cancelling the common indices, just as in Lemma~\ref{lem:middlemax}.

\begin{lemma}\label{lem:3.2}
For every row,
\[
 \frac{1}{4(1+\alpha)}\le
 \E\widetilde X^2=\frac1Z\int x^2 f(x,y)^2\,d\mu(x,y)\le\frac14 .
\]
In particular, $\E\widetilde X^2\to1/4$ along~\eqref{eq:3.1}.
\end{lemma}

\begin{proof}
The diagonal pairs alone contribute $(1+\alpha)^{-1}\E X^2$,
which gives the lower bound. For the upper bound, condition on
\[
 U=A\setminus B,\qquad V=B\setminus A
\]
in the second experiment. Put $H=[n]\setminus(U\cup V)$ and
$T=A\cap B$. Here $U$ and $V$ may have different
sizes. Once they are fixed, every pair has the form $A=U\cup T$,
$B=V\cup T$ for some $T\subseteq H$. Adding $T$ translates both
rescaled intervals by $(s_T/L,y_T)$. Thus their
intersection always has measure
\[
 \frac{\ell}{qL},\qquad \ell=1-|s_U-s_V|>0,
\]
where we have used that only pairs with $y_U=y_V$ and positive
overlap can be chosen. Consequently $T$ is uniform over the subsets
of $H$.

After centering but before rescaling, the midpoint is
\[
 s_T+\tfrac12(s_U+s_V)-\tfrac12s_{[n]}=s_T-\tfrac12s_H .
\]
Hence, given $U,V$, the law of $\widetilde X$ is that of
\[
 \frac{s_T-\tfrac12s_H}{L}+\frac{\ell U_0}{L},
\]
where $U_0$ is uniform on $[-1/2,1/2]$ and independent of $T$.
The two terms are independent and centered. Only the indices in
$H$ contribute to the variance of the midpoint, and $\ell\le1$.
It follows that
\[
 \E[\widetilde X^2\mid U,V]
 =\frac{\sum_{i\in H}a_i^2+\ell^2/3}{4L^2}\le\frac14 .
\]
Averaging over $U,V$ completes the proof.
\end{proof}

\subsection{Marking a coordinate}\label{sec:mark}

Let us go back to the first experiment. Given $(X,Y)$, can we
tell whether a fixed $i\le n$ belongs to $A$? If the
point is covered only once, we know $A$ and hence all the first $n$
signs. In fact, we know the remaining signs as well. Indeed, we can
recover
\[
 U_0=LX-s_A+\tfrac12s_{[n]}
\]
and read off the signs from the binary expansion of $U_0+1/2$,
apart from a null set of dyadic rationals.

To record just the $i$th sign, give each point sampled in the first
experiment the weight $\epsilon_i$. The resulting signed density
$f_i$ is characterized by
\[
 \int u f_i\,d\mu=\E[\epsilon_i u(X,Y)]
\]
for every bounded measurable $u$. In other words, $f_i$ is $f$
times the conditional mean of $\epsilon_i$ given the point.
Thus $|f_i|\le f$, with equality wherever $K=1$, up to a null set.
In particular, for every $i$,
\[
 \int |f_i|\,d\mu\ge \mathbb P(K(X,Y)=1)\ge1-\alpha .
\]

\smallskip
\noindent\emph{The contribution of one sign.}
To take the Fourier transform we need to keep track of the line
on which the point lies. Recall that a character of $G$ is a
homomorphism from $G$ to the unit circle. The characters form a
group $\widehat G$ under pointwise multiplication. To describe
them, write $G$ as a direct sum of cyclic groups. On a cyclic
factor of order $r$ we may send a generator to any $r$th root of
unity. The choices on the different factors are independent.
Thus there are $q$ characters, and summing a geometric series on
each factor gives
\[
 \frac1q\sum_{\chi\in\widehat G}\chi(y)\overline{\chi(y')}
   =\mathbf1_{\{y=y'\}} .
\]

Fix $\chi$ and write $\chi(y_i)=e^{\mathrm i\theta_{\chi i}}$,
choosing the phase to be zero on the binary tail and for the
trivial character. The contribution of the $i$th sign to
$e^{\mathrm itX}\chi(Y)$ is
\[
 e^{\mathrm ith_i\epsilon_i/2}\chi(y_i)^{(1+\epsilon_i)/2}
 =e^{\mathrm i\theta_{\chi i}/2}
  e^{\mathrm i\epsilon_i(h_it+\theta_{\chi i})/2}.
\]
The first factor is independent of the sign. For the second, recall
that for a uniform sign $\epsilon$,
\[
 \E e^{\mathrm i\epsilon u}=\cos u,\qquad
 \E[\epsilon e^{\mathrm i\epsilon u}]=\mathrm i\sin u .
\]
Thus marking replaces one cosine by a sine, up to a constant phase.

Put $\zeta_\chi=\exp(-\frac{\mathrm i}2\sum_i\theta_{\chi i})$.
By independence,
\[
 \begin{aligned}
 P_\chi(t)
 &:=\prod_j\cos\frac{h_jt+\theta_{\chi j}}2
   =\zeta_\chi\int e^{\mathrm itx}\chi(y)f(x,y)\,d\mu,\\
 G_{\chi i}(t)
 &:=\sin\frac{h_it+\theta_{\chi i}}2
      \prod_{j\ne i}\cos\frac{h_jt+\theta_{\chi j}}2
   =-\mathrm i\zeta_\chi\int e^{\mathrm itx}\chi(y)f_i(x,y)\,d\mu .
 \end{aligned}
\]
We will also write $G_{\chi i}=P_\chi T_{\chi i}$, where
$T_{\chi i}(t)=\tan((h_it+\theta_{\chi i})/2)$. The product formula
for $G_{\chi i}$ specifies its value at every pole of $T_{\chi i}$.

\smallskip
\noindent\emph{Two properties of the products.}
First, both products are entire and have only real zeros. Indeed,
on each compact subset of $\C$ the tail cosines differ from $1$
by $O(h_j^2)$. Since $\sum_j h_j^2<\infty$, the products converge
locally uniformly. After omitting sufficiently many initial factors,
the logarithms of the remaining factors form an absolutely and
uniformly convergent series on the compact set. Thus the tail
cannot introduce any further zeros. All zeros come from individual
factors. If $\cos w=0$ or $\sin w=0$, then $e^{2\mathrm iw}$
is $-1$ or $1$, respectively, so $w$ is real.

For each fixed row, $|X|\le M_n:=\frac12\sum_j h_j<\infty$.
Consequently, for complex $t$ the integral formulas give
\[
 |P_\chi(t)|,\ |G_{\chi i}(t)|
 \le e^{M_n|\operatorname{Im}t|}\le e^{M_n|t|}.
\]
We will use this exponential type bound in Section~\ref{sec:translates}.

The other property we need is a Fourier expression for the
second moment in Lemma~\ref{lem:3.2}. For a family $H=(H_\chi)_{\chi\in\widehat G}$
write
\[
 \|H\|_{\mathcal H}^2
  =\sum_\chi\int_\R |H_\chi(t)|^2\,\frac{dt}{2\pi}.
\]
By Plancherel on the line and character orthogonality,
\begin{equation}\label{eq:3.3}
 \|P\|_{\mathcal H}^2=Z,\qquad
 \|G_i\|_{\mathcal H}^2=\int |f_i|^2\,d\mu\le Z .
\end{equation}
Differentiating $P_\chi$ brings down a factor $\mathrm ix$ in the
integral. Applying Plancherel once more and using Lemma~\ref{lem:3.2},
we get
\[
 \frac{\|P'\|_{\mathcal H}^2}{Z}
 =\frac1Z\int x^2 f^2\,d\mu=\E\widetilde X^2\longrightarrow\frac14 .
\]
In fact, all derivatives of both products are square integrable on
the real line, since $f$ and $f_i$ are bounded and compactly
supported for each row.

\begin{remark}[An identity for the derivative]\label{rem:derivative}
There is also a direct relation between the derivative of $P$
and the marked products. Away from the zeros, differentiate
$P_\chi'/P_\chi=-\frac12\sum_i h_i T_{\chi i}$ to get
\[
 4\big((P_\chi')^2-P_\chi P_\chi''\big)
 =P_\chi^2\sum_i h_i^2(1+T_{\chi i}^2)
 =P_\chi^2+\sum_i h_i^2G_{\chi i}^2 .
\]
The convergence of the logarithms above justifies the differentiation.
All products are real on the real axis. Integrating there and summing
over $\chi$, we may use Tonelli's theorem on the right. On the left,
Plancherel gives $\langle P,P''\rangle_{\mathcal H}=-\|P'\|_{\mathcal H}^2$.
Hence
\[
 8\|P'\|_{\mathcal H}^2=Z+\sum_i h_i^2\|G_i\|_{\mathcal H}^2\le 2Z
\]
by~\eqref{eq:3.3}. This gives another proof of the upper bound in
Lemma~\ref{lem:3.2}.
\end{remark}

\subsection{Sampling at the zeros}\label{sec:sampling}

What is special about a zero of the $i$th cosine? Changing
$\epsilon_i$ from $-1$ to $1$, with the other signs fixed, moves
the point by $v_i=(h_i,y_i)$. A frequency $\rho$ is a zero of
this cosine precisely when
\[
 e^{\mathrm i\rho h_i}\chi(y_i)=-1,
 \qquad\text{or equivalently}\qquad
 \rho\in\Lambda_{\chi i}:=\frac{(2\Z+1)\pi-\theta_{\chi i}}{h_i}.
\]
Thus $e^{\mathrm i\rho x}\chi(y)$ changes sign under translation
by $v_i$. The two choices of $\epsilon_i$ cancel in $P_\chi(\rho)$
and contribute equally after marking. Of course, another cosine
may vanish at $\rho$ as well. This is why we look at $G_{\chi i}$
in a neighborhood of $\rho$.

For a function on the line we use the convention
$\widehat\varphi(t)=\int_\R e^{-\mathrm itx}\varphi(x)\,dx$.
Let $\varphi,\psi$ be Schwartz functions with compactly supported
Fourier transforms. Put
\begin{equation}\label{eq:3.4}
 \begin{aligned}
 W^\varphi_{\chi i,\rho}
 &=\int_\R G_{\chi i}(t)\widehat\varphi(t-\rho)\,\frac{dt}{2\pi},\\
 \mathcal B_n(\varphi,\psi)
 &=\frac1{cZ}\sum_i h_i^2\sum_\chi
   \sum_{\rho\in\Lambda_{\chi i}}
   W^\varphi_{\chi i,\rho}\overline{W^\psi_{\chi i,\rho}} .
 \end{aligned}
\end{equation}
The first line is a local average of the marked product. In the
second we take two such averages about the \emph{same} zero. A
shared zero occurs once for each factor that vanishes there. The
weight $h_i^2$ is the fraction of the variance of $X$ due to the
$i$th sign.

\smallskip
\noindent\emph{From zeros to translations.}
Fix $i$ and put $u(z)=\varphi(x)f_i(z)$ and $w(z)=\psi(x)f_i(z)$,
where $z=(x,y)$. We claim that
\begin{equation}\label{eq:3.5}
 \sum_\chi\sum_{\rho\in\Lambda_{\chi i}}
   W^\varphi_{\chi i,\rho}\overline{W^\psi_{\chi i,\rho}}
 =h_i\sum_{k\in\Z}(-1)^k
      \int u(z)\overline{w(z+kv_i)}\,d\mu(z).
\end{equation}
In particular, we can use $\varphi$ and $\psi$ to test the signed
density at two different locations.

To see this, Fourier inversion first gives
\[
 W^\varphi_{\chi i,\rho}
 =-\mathrm i\zeta_\chi\int e^{\mathrm i\rho x}\chi(y)u(x,y)\,d\mu .
\]
Indeed, integrating $e^{\mathrm itx}\widehat\varphi(t-\rho)$ against
$dt/(2\pi)$ gives $e^{\mathrm i\rho x}\varphi(x)$. We can evaluate
the last display by folding $u$ onto the strip
$\Omega_i=[0,h_i)\times G$. Its translates $\Omega_i+jv_i$,
$j\in\Z$, partition $\R\times G$. Since the exponential times
the character changes sign at each step, the function we obtain
on the strip is
\[
 (\Pi_i u)(z)=\sum_{j\in\Z}(-1)^j u(z+jv_i),\qquad z\in\Omega_i .
\]
Only finitely many translates contribute, since $u$ has compact
support. Thus in the formula for $W^\varphi_{\chi i,\rho}$ we may
integrate over $\Omega_i$ and replace $u$ by $\Pi_i u$.

Now the functions
\[
 e_{\chi,\rho}(x,y)=h_i^{-1/2}e^{-\mathrm i\rho x}\overline{\chi(y)},
 \qquad \chi\in\widehat G,\quad \rho\in\Lambda_{\chi i},
\]
form an orthonormal basis of $L^2(\Omega_i,\mu)$. Indeed, first
expand in the characters of $G$. For each fixed $\chi$ the
frequencies in $\Lambda_{\chi i}$ differ from $2\pi\Z/h_i$ by
a common shift. This simply multiplies the usual Fourier basis
on $[0,h_i)$ by a function of modulus one.

Taking the inner product linear in its first argument, we have
\[
 W^\varphi_{\chi i,\rho}
 =-\mathrm i\zeta_\chi\sqrt{h_i}\,
       \langle\Pi_i u,e_{\chi,\rho}\rangle .
\]
Since both tests use the same basis element, Parseval's identity
turns the left side of~\eqref{eq:3.5} into
\[
 \begin{aligned}
 h_i\int_{\Omega_i}\Pi_i u\,\overline{\Pi_i w}\,d\mu
 &=h_i\sum_{j,k\in\Z}(-1)^k
   \int_{\Omega_i}u(z+jv_i)\overline{w(z+(j+k)v_i)}\,d\mu(z)\\
 &=h_i\sum_{k\in\Z}(-1)^k
   \int u(z)\overline{w(z+kv_i)}\,d\mu(z).
 \end{aligned}
\]
In the first equality we wrote the two translation indices as
$j$ and $j+k$. In the second we used the partition by the strips
$\Omega_i+jv_i$. This proves~\eqref{eq:3.5}.

The common center will be important once more in
Section~\ref{sec:kernel}. There, after a translation taking $\rho$
to $b$, the shift in the test gives the phase $e^{-\mathrm ix(s-b)}$.
Differentiating in $x$ will cancel the denominator $s-b$
in the definition of $M_b$, giving~\eqref{eq:6.1}.

\subsection{Retaining the Gaussian weight}\label{sec:retaining}

Recall that $p(x)=e^{-2x^2}$. Although the two tests enter
\eqref{eq:3.4} symmetrically up to conjugation, we can retain
the full Gaussian weight on either one of them.

\begin{lemma}[Finite comparison]\label{lem:3.3}
For Schwartz functions $\varphi,\psi$ with compactly supported
Fourier transforms, the series in~\eqref{eq:3.4} converges absolutely
for each row. Along~\eqref{eq:3.1},
\[
 \limsup_n|\mathcal B_n(\varphi,\psi)|
 \le\left(\int_\R p(x)|\varphi(x)|\,dx\right)\|\psi\|_1 .
\]
\end{lemma}

\begin{proof}
By~\eqref{eq:3.5} and $|f_i|\le f$, we have to estimate the product
$f(z)f(z')$ at $z'=z+kv_i$. Suppose first that the intervals have
disjoint interiors. Then $f$ takes only the values $0$ and $D$
almost everywhere, so we may keep $f(z)$ and bound $f(z')$ by $D$.
How much do we lose if the intervals overlap?

Write $a=K(z)$ and $b=K(z')$. Since these are integers,
\[
 2a+a(a-1)+b(b-1)-2ab=(a-b)(a-b+1)\ge0 .
\]
Multiplying by $D^2/2$ and recalling~\eqref{eq:3.2}, we get
\[
 f(z)f(z')\le Df(z)+\tfrac12\big(R(z)+R(z')\big).
\]
Thus we can still keep $f(z)$. Each error term has integral
$D\alpha/2$ for a fixed translation. It remains to sum over $k$.

The contribution of $Df(z)$ to our bound for the absolute value
of~\eqref{eq:3.5} is
\[
 D\int |\varphi(x)|f(z)
   \left(h_i\sum_{k\in\Z}|\psi(x+kh_i)|\right)d\mu(z).
\]
The term in parentheses is a Riemann sum for $\|\psi\|_1$. We
need the approximation to be uniform in the starting point $x$
and in the coordinate $i$. In fact,
\[
 \left|h_i\sum_{k\in\Z}|\psi(x+kh_i)|-\|\psi\|_1\right|
 \le h_i\|\psi'\|_1 .
\]
Indeed, on each interval $[x+kh_i,x+(k+1)h_i]$ the variation of
$|\psi|$ is at most the integral of $|\psi'|$ over that interval.
Comparing with the left endpoint, integrating and summing proves
the estimate.

Put $M_d(\psi)=\|\psi\|_1+d\|\psi'\|_1$. Since $h_i\le d$, the
main term is at most $D\,\E|\varphi(X)|\,M_d(\psi)$. For the term
with $R(z)$, bound $|\varphi|$ by its supremum and use the same
Riemann sum. For the term with $R(z+kv_i)$, first change variables
to $z+kv_i$. The sum is now over translates of $\varphi$. In all,
the absolute value of~\eqref{eq:3.5} is at most
\[
 D\,\E|\varphi(X)|\,M_d(\psi)
 +\frac{D\alpha}{2}
    \big(\|\varphi\|_\infty M_d(\psi)+\|\psi\|_\infty M_d(\varphi)\big).
\]

This bound is independent of $i$. Applying it with the two tests
equal bounds the sums of squared moduli for each test. By
Cauchy--Schwarz and $\sum_i h_i^2=1$, the series in~\eqref{eq:3.4}
therefore converges absolutely, including the binary tail.

Finally, sum the bound with weights $h_i^2/(cZ)$. By
Lemma~\ref{lem:3.1}, $\E|\varphi(X)|\to c\int p|\varphi|$.
Also $D/Z\to1$, $\alpha\to0$ and $M_d(\psi)\to\|\psi\|_1$.
This proves the lemma.
\end{proof}

Why did we keep the density at just one point? In
Proposition~\ref{prop:6.2} we will first pass to the limit for
fixed tests and then concentrate them near $x$ and $0$,
respectively. Lemma~\ref{lem:3.3} will give
$|C(x,0)|\le e^{-2x^2}$ for the limiting kernel $C$. An application
of Cauchy--Schwarz to the two diagonal bounds would give only
$|C(x,0)|\le \sqrt{p(x)p(0)}=e^{-x^2}$. We need the factor of two
in the exponent to obtain the contradiction in~\eqref{eq:6.9}.

\begin{remark}\label{rem:subset-structure}
How much of the subset sum structure have we used? The two sampling
procedures, the identity~\eqref{eq:3.2} and the inequality for
$f(z)f(z')$ make sense for any family of intervals of equal length
on the labeled lines. The special feature of subset sums is that
adjoining $i$ to \emph{any} subset omitting it moves the point by
the same $v_i$. This allowed us to vary the common part of two
subsets freely in Lemma~\ref{lem:3.2}. The same $v_i$ determines
the $i$th cosine in the Fourier product and reappears as the
translation in~\eqref{eq:3.5}.
\end{remark}

\section{Random translates and their zeros}\label{sec:translates}

For the trivial character the first positive zero of the $i$th
cosine is $\pi/h_i\ge\pi/d$. Thus, on any fixed interval, we
eventually see none of these zeros. In~\eqref{eq:3.4}, however,
we are interested in what happens near the zeros. Where should
we put the origin?

Write the two frequencies as $t$ and $t+s$. Since
$G_{\chi i}=P_\chi T_{\chi i}$, the product of the two integrands
in~\eqref{eq:3.4} contains the factor
\[
 P_\chi(t)P_\chi(t+s)
 =P_\chi(t)^2\,\frac{P_\chi(t+s)}{P_\chi(t)}
\]
away from the zeros of $P_\chi$. This suggests choosing a character
$\chi$ and an origin $t$ jointly according to the probability law
\[
 Q_n(\{\chi\}\times dt)=P_\chi(t)^2\,\frac{dt}{2\pi Z}.
\]
The total mass is one by~\eqref{eq:3.3}. Normalize the product
to take the value one at the new origin and put
\[
 F_n(z)=\frac{P_\chi(t+z)}{P_\chi(t)},\qquad z\in\C .
\]
The denominator is nonzero almost surely. A zero $\rho$ of the
$i$th cosine now appears at $b=\rho-t$. Throughout this section
we count zeros with multiplicity.

\smallskip
\noindent\emph{What does a typical translate look like?}
Write $\E_n$ for expectation under $Q_n$. Recall the point
$(\widetilde X,\widetilde Y)$ obtained by choosing two intervals
in Section~\ref{sec:smoothing}. For real $u,v$ we have
\[
 \begin{aligned}
 \E_n[F_n(u)F_n(v)]
 &=\frac1Z\sum_\chi\int_\R P_\chi(t+u)\overline{P_\chi(t+v)}
                   \,\frac{dt}{2\pi}\\
 &=\frac1Z\int e^{\mathrm i(u-v)x} f(x,y)^2\,d\mu(x,y)
   =\E e^{\mathrm i(u-v)\widetilde X}.
 \end{aligned}
\]
Indeed, the two denominators cancel against the sampling density,
and $P_\chi$ is real on the real axis. Translating the frequency by
$u$ amounts to multiplying $f$ by $e^{\mathrm iux}$. Plancherel
and character orthogonality give the second equality, since the
constant phases cancel.

Taking $v=0$ and then $v=u$, we obtain
\[
 \E_n F_n(u)=\E e^{\mathrm iu\widetilde X}\longrightarrow e^{-u^2/8},
 \qquad \E_n F_n(u)^2=1 ,
\]
where the limit follows from Lemma~\ref{lem:3.1}. We will return
to the first identity in Section~\ref{sec:twomeans}.

Two quantities, $F_n'(0)$ and $A(F_n)$, will control $F_n$ on
every bounded set. Here, for an entire $H$ real on the real axis
with $H(0)=1$, we put
\[
 A(H)=-(\log H)''(0)=H'(0)^2-H''(0).
\]
The logarithm is taken near zero. We will see shortly how
$A(F_n)$ measures the proximity of the zeros to the origin.
Logarithmic differentiation of the cosine product gives
\begin{equation}\label{eq:4.1}
 4A(F_n)=\sum_i h_i^2(1+T_{\chi i}(t)^2)
        =1+\sum_i h_i^2 T_{\chi i}(t)^2 .
\end{equation}
The same cancellation of denominators works for the derivatives.
By Plancherel, $\E_n F_n'(0)^2=-\E_n F_n''(0)=\|P'\|_{\mathcal H}^2/Z$,
since $\langle P'',P\rangle_{\mathcal H}=-\|P'\|_{\mathcal H}^2$.
Thus Section~\ref{sec:mark} and Lemma~\ref{lem:3.2} give
\begin{equation}\label{eq:4.2}
 \E_n F_n'(0)^2=\E\widetilde X^2\longrightarrow\tfrac14,
 \qquad \E_n A(F_n)=2\E\widetilde X^2\longrightarrow\tfrac12 .
\end{equation}
Both means are bounded above by their respective limits for every row.

\subsection{The limiting product and the escaping zeros}\label{sec:escaping}

What happens to the zeros when we take a limit? Consider, for
instance,
\[
 \left(1-\frac{z^2}{m}\right)^m\longrightarrow e^{-z^2}
\]
locally uniformly on $\C$. The two distinct zeros $\pm\sqrt m$, each of
multiplicity $m$, eventually leave every bounded set. Yet the sum
of their inverse squares is always $2$. We will see that precisely
this sum determines the Gaussian factor left by the escaping zeros.
For related convergence results for random entire functions with
real zeros see~\cite{Assiotis}.

\begin{lemma}\label{lem:4.1}
The laws of $F_n$ are tight for locally uniform convergence on $\C$.
Any subsequential limit $F$ has almost surely the representation
\begin{equation}\label{eq:4.3}
 F(z)=e^{-\gamma z^2/8+\lambda z}\prod_b(1-z/b)e^{z/b},
 \qquad \gamma\ge1,\quad \lambda\in\R,\quad \sum_b b^{-2}<\infty,
\end{equation}
where $b$ ranges over the nonzero real zeros of $F$. On any fixed
horizontal strip, $F$ and each of its derivatives decay at least as
fast as a Gaussian in the real direction.
\end{lemma}

\begin{proof}
\emph{The information at the origin.}
By Section~\ref{sec:mark}, $P_\chi$ is entire of exponential type
and all its zeros are real. Its type may depend on the row.
Translation by a real number and division by a nonzero constant
preserve both properties. Thus Hadamard factorization applies to
$F_n$ and, since $F_n(0)=1$, gives
\[
 F_n(z)=e^{\lambda_n z}\prod_{F_n(b)=0}E_1(z/b),
 \qquad E_1(w)=(1-w)e^w,\qquad \sum_{F_n(b)=0}b^{-2}<\infty .
\]
The exponential in $E_1$ removes the linear term. Indeed,
$\log E_1(w)=-w^2/2+O(|w|^3)$ near zero. Comparing the first
two derivatives of $\log F_n$ at zero gives
\[
 \lambda_n=F_n'(0),\qquad A(F_n)=\sum_{F_n(b)=0}\frac1{b^2}.
\]
In particular, a zero close to the origin makes $A(F_n)$ large,
since all the summands are positive.

\smallskip
\noindent\emph{Tightness.}
Given $\epsilon>0$, we want to find a single compact family of
entire functions to which $F_n$ belongs with probability at least
$1-\epsilon$ for every $n$. The elementary inequality
\[
 |E_1(w)|^2=(1-2\operatorname{Re}w+|w|^2)e^{2\operatorname{Re}w}
 \le e^{|w|^2}
\]
gives the bound
\[
 |F_n(z)|\le \exp\bigl(|\lambda_n||z|+A(F_n)|z|^2/2\bigr).
\]
By Markov's inequality and~\eqref{eq:4.2},
\[
 Q_n\bigl(|\lambda_n|>M\ \text{or}\ A(F_n)>M\bigr)
 \le\frac1{4M^2}+\frac1{2M}.
\]
Choose $M$ so that the right side is at most $\epsilon$. The
entire functions satisfying $|H(z)|\le e^{M|z|+M|z|^2/2}$ for
every $z$ are uniformly bounded on each disk. By Montel's theorem
every sequence in this family has a locally uniformly convergent
subsequence. Its limit satisfies the same bound, as we see by
passing to the limit at each $z$. This proves compactness.

The space of entire functions with the topology of locally uniform
convergence is Polish. By Prokhorov's theorem we may pass to a
subsequence converging in law. By the Skorokhod representation
theorem we may realize any such subsequence on a common probability
space with $F_n\to F$ locally uniformly almost surely. We couple
only the functions, keeping the individual cosine factors on the
original sampling spaces.

\smallskip
\noindent\emph{What do the escaping zeros contribute?}
Fix a convergent realization. The exponential types may grow with
$n$, so we work with the factorizations of $F_n$. We have
$F(0)=1$, and convergence of derivatives gives
\[
 \lambda_n\to\lambda=F'(0),\qquad A(F_n)\to A(F).
\]
Choose $R>0$ such that $F$ has no zero on $|z|=R$. We call such
a radius admissible. By Rouch\'e's theorem the number of zeros in
this disk eventually stabilizes. Applying the same theorem on
small disjoint circles around the zeros of $F$ matches the zeros
of $F_n$ inside the disk with those of $F$, counting multiplicities.
In particular, all zeros of $F$ are real.

We know the limiting sum of inverse squares over \emph{all} the
zeros, and we can follow those inside the disk individually.
Subtracting gives
\[
 \lim_{n\to\infty}\sum_{\substack{F_n(b)=0\\ |b|>R}}\frac1{b^2}
 =A(F)-\sum_{\substack{F(b)=0\\ |b|\le R}}\frac1{b^2}.
\]
Thus $\sum_{F(b)=0}b^{-2}\le A(F)$. Define $\gamma\ge0$ by
\[
 A(F)=\sum_{F(b)=0}\frac1{b^2}+\frac{\gamma}{4}.
\]
The last term is precisely the contribution of the zeros that
escape every fixed disk.

To recover the product itself, fix $r>0$ and take $R>2r$.
On $|z|\le r$ we have
\[
 \sum_{\substack{F_n(b)=0\\ |b|>R}}\log E_1(z/b)
 =-\frac{z^2}{2}\sum_{\substack{F_n(b)=0\\ |b|>R}}b^{-2}
   +O\!\left(\frac{r^3 A(F_n)}R\right).
\]
Here each logarithm vanishes at zero and the error follows from
$|b|^{-3}\le b^{-2}/R$. The quantities $A(F_n)$ are bounded on
this realization. The factors inside the disk converge individually.
Letting $n\to\infty$ first and then $R\to\infty$ through admissible
radii, we obtain the factor $e^{-\gamma z^2/8}$ and hence the
representation in~\eqref{eq:4.3}.

\smallskip
\noindent\emph{Why must some zeros escape?}
Here we use $d\to0$. On the original sampling space, apply the
same factorization to the $i$th translated cosine divided by its
value at zero. Its zeros contribute
\[
 \frac{h_i^2}{4}\bigl(1+T_{\chi i}(t)^2\bigr)\ge\frac{h_i^2}{4}
\]
to the sum of inverse squares. Let $N_R(F_n)$ count the zeros in
$|z|\le R$. At most $N_R(F_n)$ factors have a zero there. Together
these factors carry at most $d^2N_R(F_n)$ of the total weight
$\sum_i h_i^2=1$. All zeros of the remaining factors
lie outside the disk. Counting just these zeros gives
\[
 \sum_{\substack{F_n(b)=0\\ |b|>R}} b^{-2}
 \ge \tfrac14\bigl(1-d^2N_R(F_n)\bigr).
\]
Both sides now depend only on $F_n$ and the deterministic parameter
$d$. Thus the inequality holds on the coupling, simultaneously for
positive rational $R$ and hence for all $R$ by right continuity.
For each fixed admissible $R$, the count stabilizes while $d\to0$.
Letting $n\to\infty$ and then $R\to\infty$ gives $\gamma/4\ge1/4$.

Finally, since $\sum_b b^{-2}<\infty$, the bound on $E_1$ shows
that for any $\xi>0$ a sufficiently far tail of the limiting
product is bounded by $e^{\xi|z|^2}$. The finite product left over,
times $e^{\lambda z}$, is a polynomial times an exponential of a
linear function. Taking $\xi<1/8$, the Gaussian factor in
\eqref{eq:4.3} gives Gaussian decay on every horizontal strip.
Cauchy's formula on a slightly larger strip gives the assertion
for the derivatives.
\end{proof}

We work along this subsequence henceforth. The zeros can be
enumerated measurably. Indeed, the number of zeros in an open disk
is lower semicontinuous under locally uniform convergence to a
function with value one at zero, by Rouch\'e's theorem on smaller
disks. For real zeros, disks with real centers give the counts in
open intervals. We can therefore list the positive and negative
zeros separately in order of distance from zero, repeating each
according to its multiplicity.

\subsection{Choosing a new origin}\label{sec:neworigin}

Suppose that we have chosen $(\chi,t)$ according to $Q_n$. Keep
$\chi$ fixed and choose $t'$ independently of $t$ from the same
conditional distribution. The functions viewed from $t$ and
$t'$ have the same law. Can we make this
second choice knowing only $F_n$?

Write $a=t'-t$. Given $(\chi,t)$, the density of $a$ at $u$ is
\[
 \frac{P_\chi(t+u)^2}{\int_\R P_\chi(t+v)^2\,dv}
 =\frac{F_n(u)^2}{\|F_n\|_2^2},
\]
where the norm is taken on the real line with respect to Lebesgue
measure. Moreover,
\[
 \frac{P_\chi(t'+z)}{P_\chi(t')}=\frac{F_n(a+z)}{F_n(a)}.
\]
Thus $F_n$ tells us both how to choose the new origin and which
function to associate with it.

Does this property survive in the limit? There is a difficulty.
Locally uniform convergence gives us no direct control of the
integrals of $F_n^2$ over the whole line. We will first move the
origin by a \emph{fixed} amount and only introduce the normalization
by the integral after taking the limit.

Put $g=F/\|F\|_2$. By Lemma~\ref{lem:4.1}, $0<\|F\|_2<\infty$.
For $a\in\R$ write
\[
 (\mathcal T_a H)(z)=\frac{H(a+z)}{H(a)}
\]
when $H(a)\ne0$, and assign the constant function one otherwise.

\begin{lemma}\label{lem:4.2}
For every nonnegative measurable functional $\Phi$ on the space of
entire functions,
\begin{equation}\label{eq:4.4}
 \E\Phi(F)=\E\int_\R g(a)^2\Phi(\mathcal T_a F)\,da .
\end{equation}
\end{lemma}

\begin{proof}
Fix $a\in\R$. Multiplication by $F_n(a)^2$ replaces $P_\chi(t)^2$
in the sampling density by $P_\chi(t+a)^2$. At the same time
$\mathcal T_a F_n$ is the product viewed from $t+a$, almost surely.
Changing variables from $t$ to $t+a$ gives
\[
 \E_n[F_n(a)^2\Psi(\mathcal T_a F_n)]=\E_n\Psi(F_n)
\]
for every bounded continuous $\Psi\ge0$. At a function $H$ with
$H(a)=0$ the product $|H(a)|^2\Psi(\mathcal T_a H)$ is still
continuous, since $\Psi$ is bounded. Fatou's lemma on the coupling
therefore gives
\[
 \E[F(a)^2\Psi(\mathcal T_a F)]\le\E\Psi(F).
\]
This is a domination of finite Borel measures. Indeed, taking
$\Psi=1$ bounds the mass on the left by one, and bounded
continuous functions approximate indicators of open sets from
below. By regularity the inequality holds for all nonnegative
measurable $\Psi$.

We would like to replace $F(a)^2$ on the left by $g(a)^2$. Can
we recover the missing factor $1/\|F\|_2^2$ from the translated
function? Whenever $F(a)\ne0$,
\[
 (\mathcal T_a F)(-a)=\frac1{F(a)},\qquad
 \|\mathcal T_a F\|_2^2=\frac{\|F\|_2^2}{F(a)^2}.
\]
Thus for $0\le\Phi\le1$ we take
\[
 \Psi(H)=\Phi(H)\frac{|H(-a)|^2}{\|H\|_2^2}
\]
when $0<\|H\|_2<\infty$, and zero otherwise. The norm is measurable
by integration over increasing bounded intervals. We obtain
\[
 \E[g(a)^2\Phi(\mathcal T_a F)]\le\E[g(-a)^2\Phi(F)] .
\]
The map $(a,H)\mapsto\mathcal T_a H$ is Borel by definition.
Integrating in $a$ and applying Tonelli's theorem gives
\[
 \E\int_\R g(a)^2\Phi(\mathcal T_a F)\,da\le\E\Phi(F).
\]
Both sides equal one for $\Phi=1$. Applying the inequality to
$1-\Phi$ gives the reverse inequality. Scaling and monotone
convergence now give~\eqref{eq:4.4}.
\end{proof}

The probability measure associated with $\mathcal T_a F$ has
density $s\mapsto g(s+a)^2$ for $g(a)^2\,da$-almost every $a$.
Thus the measured line has the same rooted law after moving the
origin to a point chosen from its own mass distribution. For the finite-measure
form of this invariance see
Khezeli~\cite[Example~2.4]{Khezeli}. A related random shift and
rescaling for sequences occurs in Jan{\ss}en~\cite[Theorem~2.4]{Janssen}.
Dividing by the signed value $F(a)$ will be important in the
next calculation.

\subsection{Two expressions for the mean}\label{sec:twomeans}

What is the expected value of $F(s)$ at a fixed real $s$? We
can either compute the mean on the finite rows and take a limit,
or start with $F$ and choose a new origin.

In the first case, recall that
\[
 \E_n F_n(s)=\E e^{\mathrm is\widetilde X}\longrightarrow e^{-s^2/8},
 \qquad \E_n F_n(s)^2=1 .
\]
Thus $F_n(s)$ is uniformly integrable and $\E F(s)=e^{-s^2/8}$.

For the second calculation, condition on $F$ and move the origin
to $a$ with density $g(a)^2$. The value of the new function at $s$,
multiplied by this density, is
\[
 g(a)^2\frac{F(a+s)}{F(a)}=g(a)g(a+s)
\]
off the zeros. The absolute integral of the right side is at most
one by Cauchy--Schwarz. Applying~\eqref{eq:4.4} to the positive and
negative parts of evaluation at $s$ gives
\[
 e^{-s^2/8}=\E F(s)=\E\int_\R g(a)g(a+s)\,da .
\]
Thus we know, on average, how much $g$ overlaps with a translate
of itself. For real $v\in L^2(\R)$ write
$R_v(s)=\int_\R v(a)v(a+s)\,da$.

\begin{proposition}\label{prop:4.3}
We have
\begin{equation}\label{eq:4.5}
 \E R_g(s)=e^{-s^2/8}\quad(s\in\R),\qquad
 \E|\widehat g(x)|^2=2\pi c\,p(x)\quad\text{for a.e. }x .
\end{equation}
Moreover $\E A(F)=1/2$ and the variables $A(F_n)$ are uniformly integrable.
\end{proposition}

\begin{proof}
We have just proved the first identity. By Plancherel,
\[
 R_g(s)=\int_\R e^{\mathrm isx}\frac{|\widehat g(x)|^2}{2\pi}\,dx .
\]
Since $\|g\|_2=1$, this is the characteristic function of a
probability density. By Fubini's theorem the mean of this density
has characteristic function $e^{-s^2/8}$. Uniqueness of characteristic
functions identifies the mean density as $cp$, proving the second
identity. In particular, by Tonelli's theorem,
\[
 \E\|g'\|_2^2=\frac1{2\pi}\int_\R x^2\E|\widehat g(x)|^2\,dx
 =c\int_\R x^2p(x)\,dx=\frac14 .
\]

\smallskip
\noindent\emph{Have we lost any curvature in taking expectations?}
On the coupling we have $A(F_n)\to A(F)$ almost surely. By
Fatou's lemma and~\eqref{eq:4.2} we can only conclude so far that
$\E A(F)\le1/2$. We can now compute this mean independently by
choosing a new origin once more.

At a point $a$ with $g(a)\ne0$, the sign of $g$ is constant in a
neighborhood of $a$. Logarithmic differentiation of~\eqref{eq:4.3}
therefore gives
\[
 A(\mathcal T_a F)=-(\log|g|)''(a)
   =\frac{\gamma}{4}+\sum_b\frac1{(a-b)^2}\ge0 .
\]
Multiplication by the density $g(a)^2$ clears the denominators in
the logarithmic derivative, giving
\[
 g(a)^2 A(\mathcal T_a F)=g'(a)^2-g(a)g''(a)
 \qquad\text{for a.e. }a .
\]
Applying~\eqref{eq:4.4} to the positive part of $A$ and integrating
by parts for each realization, using the decay in Lemma~\ref{lem:4.1},
we obtain
\begin{equation}\label{eq:4.6}
 \E A(F)=\E\int_\R\bigl(g'(a)^2-g(a)g''(a)\bigr)\,da
        =2\E\|g'\|_2^2=\tfrac12 .
\end{equation}
Thus the means converge. Since the variables are nonnegative, this
also gives $L^1$ convergence on the coupling. Indeed,
$\min\{A(F_n),A(F)\}\to A(F)$ in $L^1$ by dominated convergence,
and $|u-v|=u+v-2\min\{u,v\}$ for real $u,v$. This proves uniform
integrability.
\end{proof}

For a fixed realization, the escaping zeros contribute $\gamma/4$
to $A(F)$. In passing to expectations we retain the whole mean
$1/2$. In Proposition~\ref{prop:6.2} we use uniform integrability
to control the sum over the marked coordinates.

\subsection{The Gaussian contribution and cancellation}\label{sec:cancellation}

Every limiting product in~\eqref{eq:4.3} has a Gaussian factor.
When there are no zeros, $g$ is itself a translated Gaussian.
We can see such functions by taking the trivial character and
keeping $t$ bounded. How much of the mean spectrum in~\eqref{eq:4.5}
do they account for?

\begin{lemma}\label{lem:4.4}
The law of $F$ contains as a submeasure the image of
\[
 \frac{e^{-t^2/4}}{2\pi c}\,dt
 \quad\text{under}\quad t\longmapsto H_t,\qquad
 H_t(z)=e^{-z^2/8-tz/4}.
\]
This submeasure has mass $1/\sqrt2$. Subtract it from the law of
$F$ and write $\E_*$ for integration against the positive remainder,
without renormalizing it. Then
\begin{equation}\label{eq:4.7}
 \E_*|\widehat g(x)|^2=2\pi c\bigl(p(x)-p(x)^2\bigr)
 \qquad\text{for a.e. }x .
\end{equation}
In particular, almost surely on the remainder the positive and
negative parts of $g$ have equal integrals. More precisely,
\begin{equation}\label{eq:4.8}
 \int_\R g(s)\,ds=0\ \text{ a.s. on the remainder},\qquad
 J=\int_\R s g(s)\,ds,\qquad \E_*J^2\le4\pi c .
\end{equation}
\end{lemma}

\begin{proof}
\emph{The contribution of bounded frequencies.}
Write $P_0$ for the trivial character product. Fix a compact set
$K\subset\C$ and a disk centered at zero containing $K$. The zeros
of $P_0$ nearest the origin are $\pm\pi/d$. Since $d\to0$, the disk
is eventually free of zeros. On this disk we choose the analytic
branch of $\log P_0$ with $\log P_0(0)=0$. Uniformly for $z\in K$,
we have
\[
 \log P_0(z)=-z^2/8+O_K\Big(\sum_i h_i^4\Big)
            =-z^2/8+O_K(d^2).
\]
This follows by expanding $\log\cos$ at zero, since
$\sum_i h_i^2=1$ and $\sup_i h_i=d\to0$. Thus for fixed real $t$,
\[
 \frac{P_0(t+z)}{P_0(t)}
 \longrightarrow e^{-((t+z)^2-t^2)/8}=H_t(z)
\]
locally uniformly in $z$.

In the expectation of a bounded continuous $\Phi\ge0$, retain
only the trivial character and $|t|\le R$. Since $|P_0(t)|\le1$
and $Z\to c$, bounded convergence on this interval gives
\[
 \E\Phi(F)=\lim_n\E_n\Phi(F_n)
 \ge \int_{-R}^R\Phi(H_t)\frac{e^{-t^2/4}}{2\pi c}\,dt .
\]
Letting $R\to\infty$ gives the asserted domination by regularity
of finite Borel measures. The mass we have accounted for is
$2\sqrt\pi/(2\pi c)=1/\sqrt2$.

\smallskip
\noindent\emph{What remains at frequency zero?}
After $L^2$ normalization, $H_t$ on the real line becomes
\[
 \frac{H_t(s)}{\|H_t\|_2}=(2\sqrt\pi)^{-1/2}e^{-(s+t)^2/8}.
\]
A translation changes only the phase of the Fourier transform.
Thus for every $t$ the squared Fourier modulus is
$4\sqrt\pi\,e^{-4x^2}=4\sqrt\pi\,p(x)^2$. Multiplying by the
mass $1/\sqrt2$ gives $2\pi c\,p(x)^2$. Subtracting this from
$2\pi c\,p(x)$ in~\eqref{eq:4.5} proves~\eqref{eq:4.7}.

Although we have accounted for only a fraction of the probability
mass, the two expressions agree at $x=0$. There is a small point
here. We know~\eqref{eq:4.7} only for almost every $x$, so we
cannot simply substitute $x=0$. Choose nonzero $x_j\to0$ in
the set where the identity holds. Since $g$ is integrable,
$\widehat g$ is continuous. Fatou's lemma gives
\[
 0\le \E_*|\widehat g(0)|^2
 \le\liminf_j\E_*|\widehat g(x_j)|^2=0 .
\]
Hence $\int g=\widehat g(0)=0$ almost surely on the remainder.
On these samples, Gaussian decay gives
\[
 \lim_{x\to0}\frac{\widehat g(x)}x=\widehat g'(0)=-\mathrm iJ .
\]
A second application of Fatou's lemma yields
\[
 \E_* J^2\le 2\pi c\lim_{j\to\infty}
     \frac{p(x_j)-p(x_j)^2}{x_j^2}=4\pi c ,
\]
as claimed.
\end{proof}

We will see in Section~\ref{sec:coef} that $\E_*J^2=4\pi c$.
To prove equality we first need the upper bound in~\eqref{eq:4.8}
and the localization estimate of Section~\ref{sec:geometry}.

Since $F(0)=1$, the cancellation in~\eqref{eq:4.8} forces a
change of sign almost surely on the remainder. The functions
$H_t$, on the other hand, have no zeros. Thus the probability
that $F$ has no zeros is exactly $1/\sqrt2$.

Recall why we wanted this cancellation. For a zero $b$,
\[
 \int_\R\frac{g(s)}{s-b}\,ds
 =\int_\R g(s)\left(\frac1{s-b}+\frac1b\right)ds
 =\int_\R\frac{s g(s)}{b(s-b)}\,ds .
\]
On $|s|\le|b|/2$ the last integrand is bounded in absolute value
by $2|s g(s)|/b^2$, and $\sum_b b^{-2}<\infty$. To use this
gain we will need to know where the mass of $g$ lies.

\subsection{How large can the Gaussian factor be?}\label{sec:height}

We have seen that $\gamma\ge1$. To obtain an upper bound, let us
move off the real line. At height $v$, the squared modulus of
$e^{-\gamma z^2/8}$ increases by a factor $e^{\gamma v^2/4}$.
Each real zero will increase the squared modulus further. On the
other hand, we know the mean Fourier spectrum of $g$, and this
determines exactly how fast the mean squared norm can grow.

\begin{lemma}\label{lem:4.5}
Almost surely $1\le\gamma\le2$. On the remainder of
Lemma~\ref{lem:4.4} we have $\gamma<2$ almost surely.
\end{lemma}

\begin{proof}
Fix $v\in\R$. With our Fourier convention, vertical translation
gives
\[
 \widehat{g(\cdot+\mathrm iv)}(x)=e^{-vx}\widehat g(x).
\]
Indeed, put $z=s+\mathrm iv$ in the Fourier integral and move the
line of integration back to the real axis. The integrals over the
vertical sides of the rectangle tend to zero by the strip decay
in Lemma~\ref{lem:4.1}. By Plancherel, Tonelli's theorem
and~\eqref{eq:4.5},
\begin{equation}\label{eq:4.9}
 \E\int_\R |g(s+\mathrm iv)|^2\,ds
 =c\int_\R e^{-2vx}p(x)\,dx=e^{v^2/2}.
\end{equation}

Now compute the change in modulus directly from~\eqref{eq:4.3}.
The exponentials of real linear functions have the same modulus
at $s+\mathrm iv$ and $s$. For each zero $b$ the linear factor
contributes the ratio
\[
 \frac{|s+\mathrm iv-b|^2}{|s-b|^2}
 =1+\frac{v^2}{(s-b)^2}.
\]
Consequently, off the real zeros,
\begin{equation}\label{eq:4.10}
 |g(s+\mathrm iv)|^2
 =g(s)^2 e^{\gamma v^2/4}
       \prod_b\left(1+\frac{v^2}{(s-b)^2}\right).
\end{equation}
Divide by $e^{v^2/2}$. By~\eqref{eq:4.9} the resulting expression
has integral one over the product of the sample space and the real
line, for every $v$. If $\gamma>2$, the exponential factor
$e^{(\gamma-2)v^2/4}$ tends to infinity as $v\to\infty$. If
$\gamma=2$ and there is even one zero, the corresponding factor
in the product tends to infinity. In either case the normalized
expression tends to infinity for almost every $s$. Fatou's lemma
along positive integers $v\to\infty$ shows that both events have
probability zero. On the remainder there is almost surely a zero,
by Lemma~\ref{lem:4.4}, proving the strict inequality there.
\end{proof}

We will use the strict inequality at the end of
Section~\ref{sec:kernel}. For now, take $v=1$ in~\eqref{eq:4.10}.
Retaining the constant and linear terms in the product, integrating
and using~\eqref{eq:4.9} gives
\[
 \E\sum_b\int_\R\left|\frac{g(s)}{s-b}\right|^2\,ds
 \le e^{1/2}-1 .
\]
Thus moving a unit off the real line controls all the quotients
at once. Where on the line can this mass be concentrated?

\section{The geometry of the limiting functions}\label{sec:geometry}

\subsection{Locating the mass}\label{sec:locating}

For each zero $b$ of $g$, put $q_b(s)=g(s)/(s-b)$, filling in the
removable singularity at $b$. At the end of Section~\ref{sec:translates}
we obtained the first of the following two bounds. In
Section~\ref{sec:kernel} we will need the second.
\[
 \E\sum_b\int_\R |q_b(s)|^2\,ds<\infty,
 \qquad
 \E\sum_b\left(\int_\R |q_b(s)|\,ds\right)^2<\infty .
\]
Indeed, we will evaluate the Fourier transforms of the $q_b$ at
individual points. Plancherel bounds their squared integrals,
whereas for a fixed $x$ we will use $|\widehat q_b(x)|\le\|q_b\|_1$.

How can we pass from one estimate to the other? Suppose we know
that most of the mass lies near a point $u$. By Cauchy--Schwarz,
for any function $h$ on the line,
\[
 \left(\int_\R |h(s)|\,ds\right)^2
 \le \int_\R\frac{ds}{(1+|s-u|)^2}
       \int_\R |h(s)|^2(1+|s-u|)^2\,ds .
\]
The first integral is $2$, independently of $u$. If the mass is
concentrated near two points, replace $|s-u|$ by the distance to
the closer of the two. Integrating separately over the two
half-lines determined by their midpoint, we see that the first
integral is at most $4$, however far apart the two points are.
Can we find the same two points for $g$ and \emph{all} the $q_b$?

\begin{samepage}
\smallskip
\noindent\emph{Why two centers?}
For a positive integer $m$, consider
\[
 g_m(s)=c_m s^m e^{-s^2/8},\qquad \|g_m\|_2=1,\quad c_m>0 .
\]
The two maxima of $|g_m|$ are at $\pm2\sqrt m$, so the distance
between them tends to infinity. For odd $m$ the integrals on the
two half-lines cancel. With $u=2\sqrt m$ we have
\[
 \frac{g_m(u+z)}{g_m(u)}
 =e^{-z^2/8}\left((1+z/u)e^{-z/u}\right)^m .
\]
Thus the product form~\eqref{eq:4.3} allows two widely separated
peaks. We use this example only to illustrate that form, without
assuming that these functions occur in the limiting law.
\end{samepage}

\smallskip
\noindent\emph{Moving off the real line.}
Fix a sample of the form~\eqref{eq:4.3}. Recall that
\[
 |g(s+\mathrm iv)|^2=g(s)^2 e^{\gamma v^2/4}
       \prod_b\left(1+\frac{v^2}{(s-b)^2}\right)
\]
for $g(s)\ne0$. At height one the terms $1/(s-b)^2$ in this
product give us precisely the denominators we need. Moreover,
there are no zeros on this horizontal line, so we can take
logarithmic derivatives there. Put
\[
 D_v(s)=\sum_b\frac1{(s-b)^2+v^2}\quad(v\ge0),\qquad
 \mathcal L(z)=\frac{g'(z)}{g(z)}.
\]
At height zero we omit the zeros themselves in Lebesgue integrals.
Subtracting the logarithmic derivatives at two points off the
zeros cancels the linear term in the exponent and the corrections
in the canonical factors. We obtain
\begin{equation}\label{eq:5.1}
 \mathcal L(z)-\mathcal L(w)
 =-\frac\gamma4(z-w)
 +\sum_b\left(\frac1{z-b}-\frac1{w-b}\right).
\end{equation}
The differences are absolutely summable since they are
$O_{z,w}(b^{-2})$ as $|b|\to\infty$. Keeping just the constant
and linear terms in the product at height one gives
\begin{equation}\label{eq:5.2}
 |g(s)|^2+\sum_b|q_b(s)|^2
 =g(s)^2(1+D_0(s))\le |g(s+\mathrm i)|^2\qquad\text{for a.e. }s .
\end{equation}
It therefore suffices to locate the mass of a single function,
$s\mapsto |g(s+\mathrm i)|^2$.

\smallskip
\noindent\emph{How large can $g$ be at height $v$?}
The decay in Lemma~\ref{lem:4.1} holds for each sample separately.
To take expectations we need a bound with some control on the
random constant. Recall from~\eqref{eq:4.5} that the mean of
$|\widehat g(x)|^2$ is $2\pi c e^{-2x^2}$ for almost every $x$.
Thus we can afford a weight $e^{\nu x^2}$ for any $0<\nu<2$.
For a reason that will become clear in Section~\ref{sec:obstruction},
take $\nu=16/9$ and put
\[
 B^2=\frac{\sqrt{\pi/\nu}}{(2\pi)^2}
       \int_\R e^{\nu x^2}|\widehat g(x)|^2\,dx,\qquad
 \E B^2=\frac{c}{2\sqrt{\nu(2-\nu)}}=\frac9{8\sqrt\pi}.
\]
In particular $0<B<\infty$ almost surely. For any such sample,
Fourier inversion and Cauchy--Schwarz give
\begin{equation}\label{eq:5.3}
 |g(s+\mathrm iv)|^2
 \le\frac1{(2\pi)^2}\int_\R e^{\nu x^2}|\widehat g(x)|^2\,dx
               \int_\R e^{-\nu x^2-2vx}\,dx
 = B^2 e^{9v^2/16}.
\end{equation}
The last equality follows by completing the square in
$-\nu x^2-2vx=-\nu(x+v/\nu)^2+v^2/\nu$.
To justify inversion off the real axis, observe that on
$|\operatorname{Im}z|\le R$ the same argument with
$e^{R|x|}$ bounds the absolute integral in the inversion formula.
The integral defines an entire function agreeing with $g$ on the
real line and hence on $\C$. A real translation of $g$ changes
only the Fourier phase, so the bound is independent of where the
mass lies.

\begin{lemma}[Two-center localization]\label{lem:5.1}
For each sample satisfying~\eqref{eq:4.3} with $B<\infty$, one can
choose one or two real centers $u_j$ and heights $v_j\ge\sqrt7$
such that
\[
 \frac\gamma4+D_{v_j}(u_j)\le\frac58,\qquad
 |\mathcal L(u_j+\mathrm iv_j)|\le2v_j .
\]
If there are two centers, $|u_1-u_2|\ge100\max(v_1,v_2)$.
Assign $s\in\R$ to its nearest center, breaking ties in favor of
the first, and denote the resulting cells by $I_j$. For $s\in I_j$
put $r(s)=|s-u_j|$ and $v(s)=v_j$. For every fixed $k\ge0$,
\begin{equation}\label{eq:5.4}
 \int_\R g(s)^2(1+D_0(s))(1+r(s)+v(s))^k\,ds\ll_k B^2 .
\end{equation}
\end{lemma}

The case $k=2$ will give the desired $L^1$ bounds. We keep the
heights in~\eqref{eq:5.4} because in Lemma~\ref{lem:6.3} we will
measure the distance from $s$ to the complex point $u_j+\mathrm iv_j$.
There we will use $k=4$.

\subsection{A geometric obstruction to three centers}\label{sec:obstruction}

Call $z=s+\mathrm iv$, $v>0$, a candidate if $\gamma/4+D_v(s)\le5/8$
and $|\mathcal L(z)|\le2v$. We first show that among any three
candidates, two must be close compared with their heights.
In Section~\ref{sec:choosingheight} we find a candidate above
each $s$, at a height determined by $|g(s+\mathrm i)|$.

Consider the first bound. Each summand in $D_v(s)$ is the squared
modulus of $1/(z-b)$. This suggests associating to $z$ the vector
\[
 Y_z=\left(\frac{\sqrt\gamma}{2},
                  \left(\frac1{z-b}\right)_b\right),
 \qquad \|Y_z\|^2=\frac\gamma4+D_v(s).
\]
There is one coordinate for each zero, counted with multiplicity.
The additional coordinate is the same for every $z$. Its square
$\gamma/4$ is exactly the contribution of the escaping zeros in
Lemma~\ref{lem:4.1}. The vector is square summable since
$\sum_b b^{-2}<\infty$.

What is the inner product of two such vectors? Use~\eqref{eq:5.1}
at $z$ and $\overline w$, with $z,w$ in the upper half-plane.
Since $\mathcal L(\overline w)=\overline{\mathcal L(w)}$, we get
\[
 \langle Y_z,Y_w\rangle
 =\frac\gamma4+\sum_b\frac1{(z-b)(\overline w-b)}
 =-\frac{\mathcal L(z)-\overline{\mathcal L(w)}}{z-\overline w}.
\]
Here the inner product is linear in its first argument. This
Gram identity explains the second bound on a candidate. If $z=s+\mathrm iv$ and $w=t+\mathrm iu$ are candidates and
$|s-t|\ge K\max(v,u)$, then
\[
 |\langle Y_z,Y_w\rangle|
 \le\frac{2v+2u}{|s-t|}\le\frac4K .
\]
Thus well-separated candidates give nearly orthogonal vectors.

Suppose that three candidates $z_1,z_2,z_3$ satisfy this separation condition
pairwise. The common first coordinate alone gives
\[
 \left\|Y_{z_1}+Y_{z_2}+Y_{z_3}\right\|^2
 \ge \left(\frac{3\sqrt\gamma}{2}\right)^2\ge\frac94 ,
\]
where we have used $\gamma\ge1$. On expanding the square we obtain
\[
 \left\|Y_{z_1}+Y_{z_2}+Y_{z_3}\right\|^2
 \le 3\cdot\frac58+6\cdot\frac4K<\frac94
 \qquad\text{for }K=100 .
\]
This is impossible. Any bound strictly below $3/4$ for the squared
norms would work for large enough $K$. We take $5/8$ to leave
room above the coefficient $9/16$ in~\eqref{eq:5.3}. From now on
$K=100$.

\begin{remark}\label{rem:three-centers}
The Gram identity above gives the classical Nevanlinna kernel of
$-\mathcal L$. In the representation of Nedic~\cite[Section~4,
(4.1)]{Nedic} the linear coefficient is $\gamma/4$ and the measure
puts mass $\pi$ at each zero, counted with multiplicity.

The last step is a special case of the Bombieri--Hal\'asz--Montgomery
inequality~\cite{Bombieri}. Applied to the first coordinate vector
and our three vectors, it gives
\[
 \frac{3\gamma}{4}\le
 \max_j\sum_{k=1}^3|\langle Y_{z_j},Y_{z_k}\rangle|
 \le\frac58+\frac8{100}<\frac34 .
\]
There is also a geometric formulation. Delete the common coordinate
and take real parts of the inner products. The resulting vectors
have squared norms at most $3/8$ and pairwise inner products at
most $4/100-1/4=-21/100$. After normalization the inner products
would be at most $-14/25<-1/2$. Thus all three angles would exceed
$2\pi/3$, contrary to Rankin's simplex bound~\cite[Lemma~2]{Rankin}
applied in the real span of the three vectors.
\end{remark}

\subsection{Choosing a height above each point}\label{sec:choosingheight}

We want the points where $|g(s+\mathrm i)|$ is large to be close to one
of our centers. Suppose we write
\[
 |g(s+\mathrm i)|^2=eB^2 e^{-V(s)^2/16}.
\]
If we can find a center within distance $K V(s)$ of every $s$,
we immediately get Gaussian decay in the distance to the nearer
center. This suggests using $V(s)$ as the height of our candidate.
Explicitly, take the positive square root in
\[
 V(s)^2=16\log\frac{eB^2}{|g(s+\mathrm i)|^2}.
\]
By~\eqref{eq:5.3} at height one, $V(s)^2\ge16(1-9/16)=7$.
Since there are no zeros off the real line, $V$ is finite and
continuous. By the strip decay in Lemma~\ref{lem:4.1},
$V(s)\to\infty$ as $|s|\to\infty$.

\smallskip
\noindent\emph{The length of the vector.}
Fix $s$ and put $v=V(s)$, $z=s+\mathrm iv$. How does the length of $Y_z$
enter the growth of $g$ as we move up the vertical line through
$s$? It is convenient to use the square of the height as the
variable. Put
\[
 H_s(y)=\log|g(s+\mathrm i\sqrt y)|^2,\qquad y>0 .
\]
By the chain rule, followed by the inner product identity of
Section~\ref{sec:obstruction} with both points equal to $s+\mathrm it$,
we obtain, for $t>0$,
\[
 H_s'(t^2)=-\frac{\operatorname{Im}\mathcal L(s+\mathrm it)}{t}
 =\frac\gamma4+\sum_b\frac1{(s-b)^2+t^2}
 =\|Y_{s+\mathrm it}\|^2 .
\]
In particular $H_s$ is increasing and concave. Its derivative
at $v^2$ is at most the slope of the chord from $1$ to $v^2$.

Now~\eqref{eq:5.3} at height $v$ and our choice of $V(s)$ give,
for every $u\in\R$,
\[
 \log\frac{|g(s+u+\mathrm iv)|^2}{|g(s+\mathrm i)|^2}
 \le\frac9{16}v^2+\frac1{16}v^2-1
 \le\frac58(v^2-1).
\]
Here the extra $1/16$ is the difference $5/8-9/16$.
Taking $u=0$ we obtain the first bound for a candidate,
\[
 \|Y_z\|^2=H_s'(v^2)
 \le\frac{H_s(v^2)-H_s(1)}{v^2-1}\le\frac58 .
\]

\smallskip
\noindent\emph{The logarithmic derivative.}
We have already proved that $|\operatorname{Im}\mathcal L(z)|\le5v/8$.
The real part measures the rate of change of $\log|g|$ along the
horizontal line. If this rate were large, moving a distance $v$
in the direction of increase would contradict the preceding
upper bound. We only need to check how fast the rate can change.

For $|u|\le v$ we have $|z-b|\le |z+u-b|+v\le2|z+u-b|$.
Subtracting the logarithmic derivatives as in~\eqref{eq:5.1}
therefore gives
\[
 |\mathcal L(z+u)-\mathcal L(z)|
 \le |u|\left(\frac\gamma4+2D_v(s)\right)
 \le |u|\left(\frac54-\frac\gamma4\right)\le |u| .
\]
Choose $\sigma\in\{-1,1\}$ with
$\sigma\operatorname{Re}\mathcal L(z)=|\operatorname{Re}\mathcal L(z)|$.
Integrating along the horizontal segment, we have
\[
 \begin{aligned}
 \log\frac{|g(z+\sigma v)|}{|g(z)|}
 &=\int_0^v \sigma\operatorname{Re}\mathcal L(z+\sigma t)\,dt\\
 &\ge v|\operatorname{Re}\mathcal L(z)|-v^2/2 .
 \end{aligned}
\]
Since $H_s$ is increasing, $|g(z)|\ge|g(s+\mathrm i)|$. Taking $u=\sigma v$ in the
upper bound for the squared modulus therefore bounds this
logarithm by $5v^2/16$.
It follows that $|\operatorname{Re}\mathcal L(z)|\le13v/16$.
Together the two components give $|\mathcal L(z)|\le2v$, as
required.

\subsection{Selecting the centers and Gaussian decay}\label{sec:centers}

\begin{proof}[Proof of Lemma~\ref{lem:5.1}]
Above each $s$ we now have a candidate $s+\mathrm iV(s)$. Choose the first
center where $|g(s+\mathrm i)|$ is largest. Among the points too far from
this center, choose a second one by the same rule. A point too far
from both would give three separated candidates.

More precisely, take $u_1$ minimizing $V$ on $\R$. We want each
$s$ to be within $K V(s)$ of a center. Consider the closed set
\[
 E=\{s:|s-u_1|\ge K V(s)\}.
\]
If $E$ is nonempty, choose $u_2$ minimizing $V$ on $E$. Both
minima, when needed, exist since $V$ is continuous and tends to
infinity at both ends of the line. Set $v_j=V(u_j)$ and
$z_j=u_j+\mathrm iv_j$. The bounds on $D_{v_j}(u_j)$ and $\mathcal L(z_j)$
follow from Section~\ref{sec:choosingheight}. If there are two
centers, then $v_1\le v_2$ and $|u_1-u_2|\ge K v_2$. In particular,
the Gram identity of Section~\ref{sec:obstruction} gives
$|\langle Y_{z_1},Y_{z_2}\rangle|\le4/K$, a bound we will use in
Appendix~\ref{ng:local}.

Let $r(s)$ be the distance to the nearest center. Outside $E$ we
have $r(s)\le|s-u_1|<K V(s)$. For $s\in E$ we have
$V(s)\ge v_2\ge v_1$. Thus if $|s-u_2|\ge K V(s)$ as well, the
three candidates $z_1,z_2,s+\mathrm iV(s)$ would satisfy the separation
condition pairwise, contrary to Section~\ref{sec:obstruction}.
This proves $r(s)\le K V(s)$ everywhere.

We also need to bound the height $v(s)$ of the nearest center.
By minimality, $v(s)\le V(s)$ if the nearest center is $u_1$
or if $s\in E$. The only remaining possibility is a point outside
$E$ assigned to $u_2$. In that case
\[
 K v_2\le |u_1-u_2|\le |s-u_1|+|s-u_2|
 \le 2|s-u_1|<2K V(s).
\]
In all cases $r(s)+v(s)\le(K+2)V(s)$. By~\eqref{eq:5.2},
\[
 \begin{aligned}
 g(s)^2(1+D_0(s))
 &\le |g(s+\mathrm i)|^2=eB^2 e^{-V(s)^2/16}\\
 &\le eB^2\exp\left(-\frac{(r(s)+v(s))^2}{16(K+2)^2}\right)
 \qquad\text{for a.e. }s .
 \end{aligned}
\]
On each side of $u_j$ in its cell, use the variable
$t=|s-u_j|+v_j$. There are at most four such pieces. The left
side of~\eqref{eq:5.4} is therefore bounded by
\[
 4eB^2\int_0^\infty(1+t)^k e^{-t^2/(16(K+2)^2)}\,dt\ll_k B^2 .
\]
In particular, the bound is independent of the distance between
the two centers.
\end{proof}

All choices of centers are made for a fixed sample. When taking
expectations we will only use bounds in terms of measurable
quantities such as $B$ and $J$. Thus we need no measurable choice
of centers.

For almost every sample on the remainder, $\int g=0$ by~\eqref{eq:4.8}.
If there are two cells, the integral on either cell may well be
nonzero. In Lemma~\ref{lem:6.3} we will see how to use the
cancellation between the two cells even when their centers are
far apart.

\section{The limiting kernel and its curvature}\label{sec:kernel}

\subsection{Two predictions for the curvature}\label{sec:predictions}

We are now ready to complete the proof of Theorem~\ref{thm:C}.
Recall the question at the end of Section~\ref{sec:finite}. How
much do we gain by keeping the Gaussian weight on just one of the
two tests? To see the gain, we will concentrate one test at the
origin and the other at a point $x$ close to the origin.

We will show that the limit of the comparison in~\eqref{eq:3.4}
is given by a continuous kernel $C$. At the origin we will have
$C(0,0)=1$. Keeping the Gaussian weight on the test at $x$ will
give $|C(x,0)|\le e^{-2x^2}$ and hence
\[
 \liminf_{x\to0}\frac{1-\operatorname{Re}C(x,0)}{x^2}\ge2 .
\]
On the other hand, we can compute the same coefficient from the
zeros of the limiting function. We will obtain
\[
 \lim_{x\to0}\frac{1-C(x,0)}{x^2}
 =\frac{\E_*[\gamma J^2]}{4\pi c}<2 .
\]
Here, as in Lemma~\ref{lem:4.4}, $\E_*$ denotes integration over
the remainder of the law after removing the Gaussian contribution,
and $J=\int_\R s g(s)\,ds$. The contradiction will come from the
strict inequality. This is where we will use $\gamma<2$ on the
remainder.

\subsection{Marking in the limit}\label{sec:limitmark}

What becomes of the marked coordinate when we pass to the limit?
Recall that marking replaces a cosine by a sine. If $\rho$ is a
zero of the $i$th cosine, the ratio of the two factors, multiplied
by $h_i$, is
\[
 h_i T_{\chi i}(\rho+u)
 =-h_i\cot(h_i u/2)
 =-\frac2u\bigl(1+O_R(h_i^2u^2)\bigr),
 \qquad 0<|u|\le R ,
\]
for fixed $R$ and all sufficiently large $n$. Thus, near the zero,
marking amounts to dividing out one linear factor. The coefficient
$-2$ is the same for every coordinate.

Viewed from the random origin $t$, the zero $\rho$ is at
$b=\rho-t$. This suggests looking at the functions
$q_b(s)=g(s)/(s-b)$ of Section~\ref{sec:geometry}. Recall also
that both tests in~\eqref{eq:3.4} are centered at the same zero.
We therefore take the Fourier transform of $q_b$ with the origin
moved to $b$. Put
\[
 M_b(x)=\int_\R e^{-\mathrm ixu}\frac{g(b+u)}u\,du
       =\int_\R e^{-\mathrm ix(s-b)}q_b(s)\,ds
       =e^{\mathrm ixb}\widehat q_b(x).
\]
The singularity at $u=0$ is removable. The advantage of this
choice of origin is immediate. Differentiating brings down the
very factor we divided out, so that
\begin{equation}\label{eq:6.1}
 M_b'(x)=-\mathrm i e^{\mathrm ixb}\widehat g(x).
\end{equation}
In particular, at each fixed $x$, the absolute value of the
derivative is the same for every zero.

We can now define the kernel. As before, zeros are counted with
multiplicity. Let
\[
 C(x,y)=\frac4{2\pi c}\,\E\sum_b M_b(x)\overline{M_b(y)} .
\]
The factor $4$ comes from marking twice, once in each test.
We verify this interpretation in Proposition~\ref{prop:6.2}.

\smallskip
\noindent\emph{Can we sum over all the zeros?}
By Lemma~\ref{lem:5.1}, the same one or two centers work for
$g$ and all the $q_b$. If $r(s)$ is the distance to the nearer
center, then $\int_\R(1+r(s))^{-2}\,ds\le4$. Hence
\[
 \|h\|_1^2\le4\int_\R |h(s)|^2(1+r(s))^2\,ds .
\]
Apply this to $g$ and to each $q_b$. Since
$\sum_b|q_b(s)|^2=g(s)^2D_0(s)$ almost everywhere, the case $k=2$
of~\eqref{eq:5.4} gives
\begin{equation}\label{eq:6.2}
 \|g\|_1^2+\sum_b\|q_b\|_1^2+\sum_b\|q_b\|_2^2\ll B^2 .
\end{equation}
Each summand in $C$ is continuous and bounded in modulus by
$\|q_b\|_1^2$. Since $\E B^2<\infty$, dominated convergence gives
a bounded continuous Hermitian kernel. In the same way, the bound
on $\|g\|_1^2$ gives continuity of $\E|\widehat g(x)|^2$ and
$\E_*|\widehat g(x)|^2$. Thus the spectral identities
in~\eqref{eq:4.5} and~\eqref{eq:4.7} now hold at every frequency.

\subsection{The value at the origin}\label{sec:value}

Recall the vector $Y_z$ from Section~\ref{sec:obstruction}. For
a real $u$ off the zeros, the same formula gives
\[
 g(u)Y_u=\left(\frac{\sqrt\gamma}{2}g(u),
                        \bigl(q_b(u)\bigr)_b\right).
\]
Thus $g$ and all the quotients occur together in a single vector.
How much does each part contribute to the squared norm after
taking Fourier transforms? At frequency zero we will see that,
on average, the first coordinate accounts for exactly half.

\begin{lemma}\label{lem:6.1}
For every real $x$,
\[
 \E\left[\frac{\gamma}{4}|\widehat g(x)|^2
             +\sum_b |M_b(x)|^2\right]=\pi c\,p(x).
\]
In particular, $C(0,0)=1$.
\end{lemma}

\begin{proof}
We know the mean autocorrelation of $g$ from~\eqref{eq:4.5}.
Let us relate it to the autocorrelations of the $q_b$. For
$s\ne0$, set $z=u+s$ and $w=u$ in~\eqref{eq:5.1}. Multiplying
by $g(u+s)g(u)$ turns the contribution of a single zero into
\[
 g(u+s)g(u)\left(\frac1{u+s-b}-\frac1{u-b}\right)
 =-s\,q_b(u+s)q_b(u).
\]
Integrating in $u$ gives
\[
 \int_\R\bigl(g'(u+s)g(u)-g(u+s)g'(u)\bigr)\,du
 =-s\left(\frac\gamma4 R_g(s)+\sum_b R_{q_b}(s)\right),
\]
where $R_h(s)=\int_\R h(u)h(u+s)\,du$. The absolute integral
of each product $q_b(u+s)q_b(u)$ is at most $\|q_b\|_2^2$,
so~\eqref{eq:6.2} justifies the summation.

The first term on the left integrates to $R_g'(s)$. Integration
by parts shows that the second, including its sign, gives another
$R_g'(s)$. Since $|R_g'(s)|\le\|g\|_2\|g'\|_2=\|g'\|_2$ and
$\E\|g'\|_2^2=1/4$ by the proof of Proposition~\ref{prop:4.3},
we may differentiate the mean autocorrelation. We obtain
\[
 \E\left[\frac\gamma4 R_g(s)+\sum_b R_{q_b}(s)\right]
 =-\frac2s\frac{d}{ds}e^{-s^2/8}=\frac12 e^{-s^2/8}.
\]
For real $h\in L^1\cap L^2$, Fubini's theorem gives
$\|R_h\|_1\le\|h\|_1^2$ and $\widehat{R_h}=|\widehat h|^2$.
Thus~\eqref{eq:6.2} and $\gamma\le2$ allow us to take Fourier
transforms through the sum and expectation. Since
$|\widehat q_b(x)|=|M_b(x)|$ and the transform of
$\tfrac12 e^{-s^2/8}$ is $\pi c\,p(x)$, this proves the identity.

Now take $x=0$. On the remainder $\widehat g(0)=0$ by~\eqref{eq:4.8}.
On the Gaussian part $F=H_t$. Comparing the exponent of $H_t$
in Lemma~\ref{lem:4.4} with~\eqref{eq:4.3} gives $\gamma=1$.
Also $|\widehat g(0)|^2=4\sqrt\pi$ by the proof of
Lemma~\ref{lem:4.4}. Recalling the mass of this part, we get
\[
 \E\left[\frac\gamma4|\widehat g(0)|^2\right]
 =\frac1{\sqrt2}\cdot\frac14\cdot4\sqrt\pi=\frac{\pi c}{2}.
\]
The remaining $\pi c/2$ is $\E\sum_b |M_b(0)|^2$. Multiplying
by $4/(2\pi c)$ gives $C(0,0)=1$.
\end{proof}

\subsection{Passing the finite comparison to the limit}\label{sec:transfer}

We know the value of the kernel at the origin. How quickly can
$C(x,0)$ move away from this value? We return to the two tests
of Section~\ref{sec:sampling}.

\begin{proposition}\label{prop:6.2}
For Schwartz functions $\varphi,\psi$ with compactly supported
Fourier transforms, along the chosen subsequence we have
\begin{equation}\label{eq:6.3}
 \lim_{n\to\infty}\mathcal B_n(\varphi,\psi)
   =\iint_{\R^2}\varphi(x)\overline{\psi(y)}\,C(x,y)\,dx\,dy .
\end{equation}
Consequently,
\begin{equation}\label{eq:6.4}
 |C(x,y)|\le\min\{p(x),p(y)\}\qquad(x,y\in\R).
\end{equation}
\end{proposition}

There is one point to keep in mind. The expression in~\eqref{eq:3.4}
records which cosine produced each zero. In Lemma~\ref{lem:4.1}
we coupled only the entire functions. We can follow their zeros
with multiplicities, but we have no coupling of the individual
cosines. We must therefore first show that the identity of the
marked coordinate matters very little.

\begin{proof}
\emph{Moving the origin.}
Take $R$ such that both Fourier transforms are supported in
$[-R,R]$. Throughout the proof we take $n$ sufficiently large
that $dR\le1$. In the product of the two integrals in~\eqref{eq:3.4},
write the frequencies as $t$ and $t+s$. For the common zero
$\rho$ put $b=\rho-t$. The arguments of the two tests in frequency
space are now
\[
 t-\rho=-b,\qquad t+s-\rho=s-b .
\]
Thus $|b|\le R$, $|s-b|\le R$ and $|s|\le2R$ whenever the term
contributes. Writing $T_i=T_{\chi i}$ for the sampled character,
we have
\[
 G_{\chi i}(t)G_{\chi i}(t+s)
 =P_\chi(t)^2 F_n(s)T_i(t)T_i(t+s).
\]
Here we used that the marked products are real on the real axis.
The factor $P_\chi(t)^2\,dt/(2\pi Z)$ gives precisely the law
$Q_n$ of Section~\ref{sec:translates}. Consequently,
\begin{equation}\label{eq:6.5}
 \mathcal B_n(\varphi,\psi)
 =\frac1{2\pi c}\int_{-2R}^{2R}\E_n Y_n(s)\,ds ,
\end{equation}
where
\[
 Y_n(s)=F_n(s)\sum_i h_i^2 T_i(t)T_i(t+s)
  \sum_{\rho\in\Lambda_{\chi i}}
        \widehat\varphi(-b)\overline{\widehat\psi(s-b)} .
\]
For each fixed $s$ the exceptional poles have probability zero.
We justify the interchange of summation and integration below.

\smallskip
\noindent\emph{Forgetting which cosine produced the zero.}
For $\rho\in\Lambda_{\chi i}$, recall that
$T_i(\rho+u)=-\cot(h_i u/2)$. Put
\[
 \kappa_i(u)=\frac{h_i u}{2}\cot\frac{h_i u}{2},
 \qquad \kappa_i(0)=1 .
\]
The coefficient of the two tests in a single summand is exactly
\[
 h_i^2 F_n(s)T_i(t)T_i(t+s)
 =\frac{4F_n(s)}{(-b)(s-b)}\,\kappa_i(-b)\kappa_i(s-b).
\]
Only the last two factors refer to the index $i$. Since
$h_i\le d\to0$, we have $\kappa_i(u)=1+O_R(d^2)$ uniformly
for $|u|\le R$. Replacing both factors by one leaves
$\Phi_s(F_n)$, where
\[
 \Phi_s(H)=4\sum_{H(b)=0}
    \frac1{-b}\,\frac{H(s)}{s-b}\,
       \widehat\varphi(-b)\overline{\widehat\psi(s-b)} .
\]
Here $H$ has only real zeros and $H(0)=1$. At $s=b$ we use
$H'(b)$ for the quotient. A zero of multiplicity $m$ occurs $m$
times, as it did in the marked sum.

Can a large number of zeros make the total error appreciable?
For fixed $s$, almost surely $F_n(s)\ne0$. Cauchy--Schwarz over
the zeros gives
\[
 \sum_{F_n(b)=0}\frac{|F_n(s)|}{|b|\,|s-b|}
 \le |F_n(s)|
 \left(\sum_b\frac1{b^2}\right)^{1/2}
 \left(\sum_b\frac1{(s-b)^2}\right)^{1/2}.
\]
The two sums on the right are familiar. The first is $A(F_n)$
by Section~\ref{sec:escaping}. Viewed from $s$, the zeros are at
$b-s$, so the second is $A(\mathcal T_s F_n)$. Put
\[
 U_n(s)=|F_n(s)|\sqrt{A(F_n)A(\mathcal T_s F_n)} .
\]
For sufficiently large $n$, the sums of absolute values both
before and after the replacement are $\ll_{\varphi,\psi}U_n(s)$,
and
\[
 |Y_n(s)-\Phi_s(F_n)|\ll_{\varphi,\psi}d^2 U_n(s).
\]

This is where we need the last assertion of Proposition~\ref{prop:4.3}.
Recall from the proof of Lemma~\ref{lem:4.2} that the weight
$F_n(s)^2$ moves the origin from $t$ to $t+s$. In particular,
\[
 \E_n[F_n(s)^2 A(\mathcal T_s F_n)]=\E_n A(F_n).
\]
This follows directly by changing the variable of integration
in $Q_n$. Hence, for any event $E$, a second application of
Cauchy--Schwarz gives
\[
 \E_n[\mathbf1_E U_n(s)]
 \le\bigl(\E_n[\mathbf1_E A(F_n)]\,\E_n A(F_n)\bigr)^{1/2}.
\]
Taking $E$ to be the whole space gives a bound uniform in $n,s$.
This justifies Fubini in~\eqref{eq:6.5} for all sufficiently large
$n$ and shows that the replacement error tends to zero in $L^1$
uniformly in $s$. For events of small probability the right side
is uniformly small, by uniform integrability of $A(F_n)$. Thus
the variables $\Phi_s(F_n)$ are uniformly integrable as well.

\smallskip
\noindent\emph{Following the zeros.}
We can now work on the coupling of Lemma~\ref{lem:4.1}. Fix $s$
and a realization on which $F_n\to F$ locally uniformly. Enclose
$[-R,R]$ in a disk with zero-free boundary for $F$. Rouch\'e's
theorem matches the finitely many zeros inside, counting
multiplicities. They stay away from zero since $F(0)=1$.

What if a zero $b_n$ approaches $s$? For any matched sequence
$b_n\to b$, write
\[
 \frac{F_n(s)}{s-b_n}
 =\int_0^1 F_n'\bigl(b_n+\theta(s-b_n)\bigr)\,d\theta .
\]
Locally uniform convergence of the derivatives gives convergence
to the corresponding quotient for $F$, even when $s=b$ or several
zeros coalesce. At the endpoints of the test windows the
corresponding Fourier transforms vanish by continuity. It follows
that $\Phi_s(F_n)\to\Phi_s(F)$ almost
surely. Uniform integrability allows us to take expectations. The
uniform bound on the means then allows us to integrate over $s$,
giving
\[
 \lim_n\mathcal B_n(\varphi,\psi)
 =\frac1{2\pi c}\int_{-2R}^{2R}\E\Phi_s(F)\,ds .
\]

\smallskip
\noindent\emph{Choosing a fresh origin.}
How do the two factors $M_b$ arise from this expression? Apply
the change of origin~\eqref{eq:4.4} to $\Phi_s(F)$. This is
permissible since the identity extends by linearity to integrable
complex-valued functions. When the new origin is $a$, the zero $b$
moves to $b-a$. The two denominators become $a-b$ and $a+s-b$.
Multiplication by the density of $a$ gives the factorization
\[
 g(a)^2\,\frac{(\mathcal T_a F)(s)}{(a-b)(a+s-b)}
 =\frac{g(a)}{a-b}\,\frac{g(a+s)}{a+s-b}
 =q_b(a)q_b(a+s)
\]
for almost every $a$. The two tests have the same arguments
$a-b$ and $a+s-b$. With $v=a+s$ the two integrals separate,
and we obtain
\[
 \begin{aligned}
 \lim_n\mathcal B_n(\varphi,\psi)
 =\frac4{2\pi c}\E\sum_b
   &\left(\int_\R q_b(a)\widehat\varphi(a-b)\,da\right)
   \overline{\left(\int_\R q_b(v)\widehat\psi(v-b)\,dv\right)} .
 \end{aligned}
\]
Indeed, the integrand vanishes for $|v-a|>2R$ and the absolute
double integral for each zero is at most
$\|q_b\|_1^2\|\widehat\varphi\|_\infty\|\widehat\psi\|_\infty$.
Thus~\eqref{eq:6.2} justifies the rearrangement. Finally, by the
definition of the Fourier transform,
\[
 \int_\R q_b(a)\widehat\varphi(a-b)\,da
 =\int_\R\varphi(x)
     \left(\int_\R e^{-\mathrm ix(a-b)}q_b(a)\,da\right)dx
 =\int_\R\varphi(x)M_b(x)\,dx .
\]
The analogous identity for $\psi$ and another application
of~\eqref{eq:6.2} give~\eqref{eq:6.3}.

\smallskip
\noindent\emph{Concentrating the tests.}
It remains to pass from averages of $C$ to its values at
individual points. Choose a nonnegative Schwartz function $\eta$
of integral one with compactly supported Fourier transform.
For instance, normalize $|\widehat\zeta|^2$ with
$0\ne\zeta\in C_c^\infty(\R)$. Put
$\eta_\epsilon(u)=\epsilon^{-1}\eta(u/\epsilon)$.
For fixed $\epsilon>0$ take the two tests to be translates of
$\eta_\epsilon$ centered at $x$ and $y$. By~\eqref{eq:6.3} and
Lemma~\ref{lem:3.3},
\[
 \left|\iint_{\R^2} C(u,v)\eta_\epsilon(u-x)\eta_\epsilon(v-y)
                  \,du\,dv\right|
 \le\int_\R p(u)\eta_\epsilon(u-x)\,du .
\]
We have taken the limit in $n$ with the tests fixed. Now let
$\epsilon\downarrow0$. Boundedness and continuity give
$|C(x,y)|\le p(x)$, and Hermitian symmetry gives the other bound.
\end{proof}

Taking $y=0$ and using Lemma~\ref{lem:6.1}, we have proved
\[
 1-\operatorname{Re}C(x,0)\ge 1-e^{-2x^2}=2x^2+O(x^4).
\]
This is the first prediction of Section~\ref{sec:predictions}.
We will now compute the coefficient directly.

\subsection{Summing over the zeros}\label{sec:sumzeros}

The Gaussian functions in Lemma~\ref{lem:4.4} have no zeros.
Thus we may write
\[
 C(x,0)=\frac{2}{\pi c}\,\E_*\sum_b M_b(x)M_b(0),
\]
where we used that $M_b(0)$ is real. By~\eqref{eq:6.1},
\[
 \left|\frac{d}{dx}\bigl(M_b(x)M_b(0)\bigr)\right|
 =|\widehat g(x)|\,|M_b(0)|.
\]
Only the last factor depends on $b$. We already know that
$\E_*\sum_b|M_b(0)|^2=\pi c/2$. We now need to sum the absolute
values \emph{before} squaring. We also need to know how fast the
first factor tends to zero as $x\to0$. The same choice of centers
will give us both estimates.

\begin{lemma}\label{lem:6.3}
Almost surely on the remainder,
\begin{equation}\label{eq:6.6}
 \sum_b M_b(0)=\frac{\gamma J}{4},\qquad
 \sum_b |M_b(0)|\ll B+|J| .
\end{equation}
Moreover, on the same event, for every $x\in\R$,
\[
 |\widehat g(x)|\ll |x|(B+|J|).
\]
\end{lemma}

\begin{proof}
\emph{The signed sum.}
Fix a sample on the remainder with $\int g=0$. Since $F(0)=1$,
zero is a permissible reference point in~\eqref{eq:5.1}. Set
$z=s$ and $w=0$ there and multiply by $g(s)$ to obtain
\[
 g'(s)-\mathcal L(0)g(s)
 =-\frac\gamma4 s g(s)
   +g(s)\sum_b\left(\frac1{s-b}+\frac1b\right)
\]
off the zeros. As suggested in Section~\ref{intro:ideas}, the
additional term $1/b$ makes the sum absolutely convergent without
changing the integral of any one summand. Indeed, Cauchy--Schwarz
and~\eqref{eq:5.2} give
\[
 \begin{aligned}
 |g(s)|\sum_b\left|\frac1{s-b}+\frac1b\right|
 &\le |s|\,|g(s)|\sqrt{D_0(s)}
                  \left(\sum_b b^{-2}\right)^{1/2}\\
 &\le |s|\,|g(s+\mathrm i)|\left(\sum_b b^{-2}\right)^{1/2}.
 \end{aligned}
\]
For this sample the last expression is integrable by
Lemma~\ref{lem:4.1}. We may therefore integrate term by term.
Since $\int g'=\int g=0$, we get
\[
 0=-\frac\gamma4 J+\sum_b M_b(0).
\]

\smallskip
\noindent\emph{Why do we need the two centers?}
The preceding argument also shows that $\sum_b|M_b(0)|$ is finite
for this sample. Its bound involves the first absolute moment of
$|g(s+\mathrm i)|$ about zero. The mass, however, may lie very far from
zero. To get a bound we can square and average, we will choose
a separate reference point in each of the cells of
Lemma~\ref{lem:5.1}.

Write
\[
 z_j=u_j+\mathrm iv_j,\qquad
 c_j=\int_{I_j} g(s)\,ds,\qquad
 L_j=\int_{I_j}|s-u_j|\,|g(s)|\,ds .
\]
By Cauchy--Schwarz and~\eqref{eq:5.4} with $k=4$,
\[
 \sum_j L_j=\int_\R r|g|
 \le\left(\int_\R g^2(1+r)^4\right)^{1/2}
     \left(\int_\R(1+r)^{-2}\right)^{1/2}\ll B .
\]
With one cell, $c_1=0$. With two cells, we know only that
$c_1+c_2=0$. How large can either signed mass be if the two
centers are far apart? Write the first moment as
\[
 J=(u_1-u_2)c_1+\sum_{j=1}^2\int_{I_j}(s-u_j)g(s)\,ds .
\]
Consequently,
\begin{equation}\label{eq:6.7}
 |c_1|\,|u_1-u_2|\le |J|+L_1+L_2 .
\end{equation}
Thus the farther apart the centers are, the smaller the signed
masses must be for a given value of $|J|+L_1+L_2$.

\smallskip
\noindent\emph{The Fourier transform near zero.}
If we subtract $1$ from $e^{-\mathrm ixs}$ in the integral defining
$\widehat g(x)$, we encounter the first absolute moment of $g$
about zero. Instead, on each $I_j$ subtract the value of the
exponential at $u_j$. Since $c_1+c_2=0$ in the two-cell case,
\[
 \begin{aligned}
 \widehat g(x)={}&\sum_j\int_{I_j}
   \bigl(e^{-\mathrm ixs}-e^{-\mathrm ixu_j}\bigr)g(s)\,ds\\
 &+c_1\bigl(e^{-\mathrm ixu_1}-e^{-\mathrm ixu_2}\bigr).
 \end{aligned}
\]
With one cell the second line is absent since $c_1=0$.
Since $|e^{-\mathrm ixs}-e^{-\mathrm ixu}|\le |x|\,|s-u|$, the
first line is bounded in absolute value by $|x|\sum_j L_j$ and
the second by $|x|\,|c_1|\,|u_1-u_2|$. Thus by~\eqref{eq:6.7},
in either case,
\[
 |\widehat g(x)|\le |x|\Bigl(|J|+2\sum_j L_j\Bigr)
 \ll |x|(B+|J|).
\]

\smallskip
\noindent\emph{The absolute sum.}
On $I_j$ subtract the constant $(z_j-b)^{-1}$ from $(s-b)^{-1}$.
Combine the terms we have subtracted before taking absolute values.
Using $c_2=-c_1$, we obtain
\[
 \begin{aligned}
 M_b(0)={}&\sum_j\int_{I_j}g(s)
       \left(\frac1{s-b}-\frac1{z_j-b}\right)\,ds\\
   &+c_1\left(\frac1{z_1-b}-\frac1{z_2-b}\right),
 \end{aligned}
\]
with the second line absent in the one-cell case. We again have
differences of reciprocals in every term.

For the first line, Cauchy--Schwarz over the zeros gives, for
almost every $s$,
\[
 \sum_b\left|\frac1{s-b}-\frac1{z_j-b}\right|
 \le |s-z_j|\sqrt{D_0(s)D_{v_j}(u_j)} .
\]
We chose the heights so that
$D_{v_j}(u_j)\le5/8$, and $|s-z_j|\le r(s)+v(s)$ on $I_j$.
Thus the contribution to the absolute sum is bounded by a
constant times
\[
 \begin{aligned}
 &\int_\R |g(s)|\sqrt{D_0(s)}(r(s)+v(s))\,ds\\
 &\quad\le
 \left(\int_\R g^2D_0(1+r+v)^4\,ds\right)^{1/2}
 \left(\int_\R(1+r)^{-2}\,ds\right)^{1/2}\ll B
 \end{aligned}
\]
by~\eqref{eq:5.4}. For the second line the same inequality over
the zeros gives the bound
\[
 |c_1|\,|z_1-z_2|\sqrt{D_{v_1}(u_1)D_{v_2}(u_2)}
 \ll |c_1|\,|u_1-u_2|\ll |J|+B .
\]
Here we used $|u_1-u_2|\ge100\max(v_1,v_2)$ and~\eqref{eq:6.7}.
Putting the two estimates together gives
$\sum_b|M_b(0)|\ll B+|J|$. Both $B$ and $J$ have finite second
moments on the remainder by Section~\ref{sec:locating}
and~\eqref{eq:4.8}. This completes the proof.
\end{proof}

\subsection{Breaking the Gaussian barrier}\label{sec:coef}

Let us first see what answer to expect. On the remainder we have
$\widehat g(0)=0$ and $\widehat g'(0)=-\mathrm iJ$. Thus
by~\eqref{eq:6.1}, for every zero $b$,
\[
 M_b'(0)=0,\qquad M_b''(0)=-J .
\]
Indeed, the term obtained by differentiating the exponential in
\eqref{eq:6.1} vanishes at zero. Consequently, for each fixed
zero $b$, as $x\to0$,
\[
 M_b(x)=M_b(0)-\frac{x^2}{2}J+o(x^2).
\]
The rate of convergence here may depend on $b$.

If we could sum this expansion against $M_b(0)$ and take
expectations, the coefficient of $x^2$ in $1-C(x,0)$ would be
\[
 \frac1{\pi c}\E_*\left[J\sum_b M_b(0)\right]
 =\frac{\E_*[\gamma J^2]}{4\pi c}
\]
by Lemma~\ref{lem:6.3}. How do we justify this calculation?

\begin{proof}[Conclusion of the proof of Theorem~\ref{thm:C}]
The point is that $|M_b'(x)|=|\widehat g(x)|$ for every zero $b$.
Integrating from $0$ to $x$ and using Lemma~\ref{lem:6.3}, we obtain
almost surely on the remainder, for $x\ne0$,
\[
 \left|\frac{M_b(0)-M_b(x)}{x^2}\right|
 \le\frac1{|x|}\int_0^1|\widehat g(tx)|\,dt
 \ll B+|J| .
\]
This bound is independent of $b$. Multiplying by $|M_b(0)|$ gives
a summable bound for the individual terms. Indeed, by~\eqref{eq:6.6},
\[
 \sum_b\left|\frac{M_b(0)-M_b(x)}{x^2}M_b(0)\right|
 \ll (B+|J|)\sum_b|M_b(0)|\ll (B+|J|)^2 .
\]
The right side is integrable on the remainder. We can therefore
apply dominated convergence first to the sum over $b$ and then
to the expectation. Recalling that $C(0,0)=1$, we obtain
\[
 \begin{aligned}
 \lim_{x\to0}\frac{1-C(x,0)}{x^2}
 &=\frac{2}{\pi c}\,\E_*\sum_b
       \lim_{x\to0}\frac{M_b(0)-M_b(x)}{x^2}\,M_b(0)\\
 &=\frac1{\pi c}\,\E_*\left[J\sum_b M_b(0)\right]
   =\frac{\E_*[\gamma J^2]}{4\pi c}.
 \end{aligned}
\]

\begin{samepage}
Is this coefficient a weighted average of $\gamma$? For this we
need to know whether the bound $\E_*J^2\le4\pi c$ in~\eqref{eq:4.8}
is an equality. We can now return to the proof of Lemma~\ref{lem:4.4}
and use dominated convergence. Indeed, almost surely on the remainder,
$\widehat g(x)/x\to-\mathrm iJ$ and
$|\widehat g(x)/x|^2\ll (B+|J|)^2$ for $x\ne0$.
Since~\eqref{eq:4.7} holds at every frequency by
Section~\ref{sec:limitmark}, we get
\begin{equation}\label{eq:6.8}
 \E_*J^2
 =\lim_{x\to0}\E_*\left|\frac{\widehat g(x)}x\right|^2
 =2\pi c\lim_{x\to0}\frac{p(x)-p(x)^2}{x^2}
 =4\pi c .
\end{equation}
\end{samepage}

Thus the weights $J^2/(4\pi c)$ have total mass one on the
remainder. Since $\gamma<2$ almost surely there by
Lemma~\ref{lem:4.5}, its weighted average is strictly less than two.
Combining this with $|C(x,0)|\le e^{-2x^2}$ from
Proposition~\ref{prop:6.2}, we arrive at the contradiction
\begin{equation}\label{eq:6.9}
 2\le \lim_{x\to0}\frac{1-\operatorname{Re}C(x,0)}{x^2}
   =\frac{\E_*[\gamma J^2]}{\E_*J^2}<2 .
\end{equation}
This completes the proof of Theorem~\ref{thm:C}.
\end{proof}

\section{Integer packing and a sharp variance inequality}\label{sec:packing}

We return to the question raised in Section~\ref{intro:middle}.
Given $N$ distinct integers, what if most of the collisions modulo
$N$ occur in a single residue class? A class of size $k$ gives rise
to $k(k-1)$ ordered collisions. Since successive integers in this
class are at least $N$ apart, their contribution to the sum of
squared distances from the mean is at least $N^2k(k^2-1)/12$ by
Lemma~\ref{lem:spacing}. Thus, while the number of collisions grows
quadratically in $k$, this contribution grows cubically.

\begin{theorem}\label{thm:7.1}
Let $N\ge1$ and let $X$ be uniform on $N$ distinct integers. If $E$
counts ordered pairs of distinct points of its support congruent
modulo $N$, then
\[
 W:=\Var(X)-\frac{N^2-1}{12}
 \ \ge\ \frac{(1+1/N)^2}{12}\,E^2 .
\]
For $E>0$ equality holds precisely for arithmetic progressions of
step $N$. For $E=0$ equality holds precisely for consecutive integers.
\end{theorem}

\begin{proof}
If $E=0$, apply Lemma~\ref{lem:spacing} to $X$ with $h=1$.
Equality holds precisely when the support consists of consecutive
integers.

Suppose $E>0$. Denote the sizes of the residue classes containing
at least two points by $k_1,\ldots,k_d$. Put $P=\sum_{j=1}^d k_j$.
Thus $P$ is the number of points which have at least one collision
partner.

How does the square of the number of collisions arise? Each of the
$k_j$ points in the $j$th class has exactly $k_j-1$ partners. Applying
Cauchy--Schwarz to these counts over the $P$ points gives
\[
 E^2=\left(\sum_{j=1}^d k_j(k_j-1)\right)^2
 \le P\sum_{j=1}^d k_j(k_j-1)^2 .
\]
It therefore suffices to show that
\[
 12W\ge (1+N^{-1})^2P\sum_{j=1}^d k_j(k_j-1)^2 .
\]

Apply Lemma~\ref{lem:spacing} to each of the $d$ classes with
$h=N$, taking the same center $\E X$ for all of them. Group the
remaining $N-P$ points together and apply the lemma with $h=1$,
taking their contribution to be zero when $P=N$. We obtain
\[
 12N\Var(X)\ge (N-P)\big((N-P)^2-1\big)
           +N^2\sum_{j=1}^d k_j(k_j^2-1).
\]
Divide by $N$ and subtract $N^2-1$, the contribution of $N$
consecutive integers. Combining the term $-3NP$ from the expansion
of $(N-P)^3/N$ with the sum over the classes gives
\[
 \begin{aligned}
 12W
 &\ge (3-P/N)P^2+P/N+N\sum_{j=1}^d k_j(k_j^2-4)\\
 &\ge 2P^2+P^2/N^2+P\sum_{j=1}^d k_j(k_j^2-4)\\
 &=P\sum_{j=1}^d k_j(k_j^2-2+N^{-2}).
 \end{aligned}
\]
The second inequality uses $P\le N$ and $k_j\ge2$.

We can now compare the two sums term by term. For $2\le k\le N$,
\[
 k^2-2+N^{-2}-(1+N^{-1})^2(k-1)^2
 =(1-k/N)\big(2k-3+(k-2)/N\big)\ge0.
\]
This proves the desired bound. The last inequality is strict for
$k<N$, so equality forces a single class of size $N$. Equality in
the spacing estimate then forces a progression of step $N$.
Conversely, such a progression has $E=N(N-1)$ and variance
$N^2(N^2-1)/12$, giving equality.
\end{proof}

\begin{proof}[Proof of Corollary~\ref{cor:packing}]
Put $m=\lfloor n/2\rfloor$ and $N=\binom nm$. Reduce the integer
entries $b_1,\ldots,b_n$ modulo $N$ and apply Theorem~\ref{thm:A} in
$\Z/N\Z$. The middle sums are distinct as integers, so the ordered
collision count $E_m$ is exactly the number $E$ in
Theorem~\ref{thm:7.1} for their uniform law. For sufficiently large $n$
we have $E\ge\varepsilon N$, whence
\begin{equation}\label{eq:7.1}
 \sigma^2:=\Var(S)\ge\frac{N^2-1}{12}
     +\frac{\varepsilon^2(N+1)^2}{12}
 \ge(1+\varepsilon^2)\frac{N^2-1}{12}.
\end{equation}

We have proved the assertion about the variance. Could a small
number of sums lying very far from the others account for the
entire excess variance?

Fix an interval $I$ of $N$ consecutive integers and let $u$ be its
midpoint. Put $X=S-u$ and $a=\E S-u$. Each integer in $I$ has
probability at most $1/N$ by distinctness. Since
$\E X^2=\sigma^2+a^2$, we have by~\eqref{eq:7.1}
\[
 \E[X^2\mathbf1_{\{S\in I\}}]
 \le\frac1N\sum_{j\in I}(j-u)^2
 =\frac{N^2-1}{12}\le\frac{\E X^2}{1+\varepsilon^2}.
\]
Thus a positive proportion of the second moment must come from
the sums outside $I$. By Cauchy--Schwarz,
\[
 \frac{\varepsilon^2}{1+\varepsilon^2}\E X^2
 \le \E[X^2\mathbf1_{\{S\notin I\}}]
 \le \sqrt{\mathbb P(S\notin I)\,\E X^4}.
\]
It therefore suffices to bound $\E X^4$ by a constant times
$(\E X^2)^2$. We will show that the constant $6$ works for
every $u\in\R$.

\smallskip
\noindent\emph{The fourth moment.}
For a sum of independent signs with given coefficients we could
simply expand the fourth power and take expectations. How can we
use independent signs when we have to choose exactly $m$ indices?

Choose a uniform random matching $\mathcal M$ of $m$ pairs from
$[n]$, leaving one index unmatched when $n$ is odd. From each pair
choose one endpoint by an independent fair coin toss. By permutation
symmetry the resulting $m$-set is uniform.

To compare the second moments before and after conditioning on
$\mathcal M$, write
\[
 \bar b=\frac1n\sum_{i=1}^n b_i,\qquad
 b_i'=b_i-\bar b,\qquad V=\sum_{i=1}^n(b_i')^2 .
\]
For a uniform $m$-set the probability of including a given index
is $m/n$, and that of including two given distinct indices is
$m(m-1)/(n(n-1))$. Since $S-\E S$ is the sum of the chosen $b_i'$
and $\sum_{i\ne j}b_i'b_j'=-V$, expanding the square gives
\[
 \sigma^2=\left(\frac mn-\frac{m(m-1)}{n(n-1)}\right)V
 =\frac{m(n-m)}{n(n-1)}V\ge\frac V4.
\]
Now fix the matching. Let $b$ be the centered entry at the unmatched index, or zero when
$n$ is even. For each pair $e=\{i,j\}$ with $i<j$, the centered
entry chosen from the pair is
\[
 \frac{b_i'+b_j'}2+d_e\epsilon_e,\qquad
 d_e=\frac{b_i'-b_j'}2 ,
\]
where the $\epsilon_e$ are independent uniform signs. The pair averages sum to $-b/2$. Since $\E S=m\bar b$,
\[
 X=\beta+\sum_{e\in\mathcal M}d_e\epsilon_e,\qquad \beta=a-b/2 .
\]

How large can the second moment be for a given matching? Put
$T=\sum_e d_e^2$. Since $d_e^2\le((b_i')^2+(b_j')^2)/2$, we have
$T\le(V-b^2)/2$. Consequently,
\[
 H:=\E[X^2\mid\mathcal M]=\beta^2+T
 \le 2a^2+\frac{b^2}2+\frac{V-b^2}2
 \le 2(a^2+\sigma^2)=2\E X^2 .
\]
Only even powers of each sign survive in the fourth moment. Thus
\[
 \begin{aligned}
 \E[X^4\mid\mathcal M]
 &=\beta^4+6\beta^2T+\sum_e d_e^4+6\sum_{e<e'}d_e^2d_{e'}^2\\
 &=3H^2-2\beta^4-2\sum_e d_e^4\le 3H^2 ,
 \end{aligned}
\]
where the pair sum uses any ordering of the edges. We use the
bound on $H$ for one factor and average the other. This gives
\[
 \E X^4\le 3\E H^2\le 6(\E X^2)\E H=6(\E X^2)^2 .
\]
Returning to the sums outside $I$, we obtain
\[
 \mathbb P(S\notin I)\ge
 \frac16\left(\frac{\varepsilon^2}{1+\varepsilon^2}\right)^2 .
\]
Taking $\delta$ to be the smaller of this constant and $\varepsilon^2$
proves both assertions. Complementation sends each sum $s$ to
$\sum_i b_i-s$, so both bounds hold also at rank $n-m$.
\end{proof}

\begin{remark}\label{rem:fourth-moment}
Theorem~\ref{thm:7.1} applies to any set of $N$ distinct integers.
Once we have~\eqref{eq:7.1}, the only further property of middle
sums used to deduce the packing assertion is the fourth moment
bound about an arbitrary center.
\end{remark}

\clearpage
\appendix
\begingroup
\newtheorem{ngtheorem}{Theorem}[section]
\newcommand{\ngE}{\mathbb E}
\newcommand{\ngEs}{\mathbb E_*}
\newcommand{\ngR}{\mathbb R}
\newcommand{\ngZ}{\mathbb Z}
\newcommand{\ngG}{\widehat g}
\newcommand{\ngav}{\operatorname{Av}}
\newcommand{\ngF}{\mathcal F}
\newcommand{\ngQ}{\mathcal Q}
\newcommand{\ngi}{\mathrm i}
\newcommand{\ngd}{\,\mathrm d}
\section{Explicit gaps for binary and ternary sums}\label{ng:section}

The group is trivial throughout the appendix. We use $q$ for the number
of digits and set $v_q=(q^2-1)/3$ for $q=2,3$. Say that the $q$-ary sums of a real row
$a_1,\ldots,a_n$ are $1$-separated if the values of $\sum_i u_i a_i$
at any two distinct words $u\in\{0,\ldots,q-1\}^n$ differ by at least one
in absolute value. Put
\[
 c=\sqrt{2/\pi},\qquad \kappa=2^{-2^{3074}}.
\]

\begin{ngtheorem}\label{ng:thm}
For $q\in\{2,3\}$ and all sufficiently large $n$, every row with
$1$-separated $q$-ary sums satisfies
\begin{equation}\label{ng:claim}
 \max_i |a_i|\ \ge\ \frac{c+\kappa}{\sqrt{v_q}}\,\frac{q^n}{\sqrt n}.
\end{equation}
In particular, let $f(n)$ be the least possible largest element of an
$n$-element set of positive integers with distinct subset sums. Let $g_3(n)$
be the least possible largest element of an $n$-element set of positive
integers whose set of subset sums contains no nonconstant three-term
arithmetic progression. Then
\begin{equation}\label{ng:consequences}
 f(n)\ge\left(\sqrt{\frac2\pi}+\kappa\right)\frac{2^n}{\sqrt n},
 \qquad
 g_3(n)\ge\left(\frac{\sqrt3}{2\sqrt\pi}+
                      \sqrt{\frac38}\,\kappa\right)\frac{3^n}{\sqrt n}.
\end{equation}
\end{ngtheorem}

The gains in \eqref{ng:consequences} are explicit. The compactness argument
in Section~\ref{sec:translates} leaves the starting value of $n$ unspecified.
These inequalities improve the leading constants in the bounds of
Dubroff, Fox and Xu~\cite{DFX} for distinct sums and of
Korsky~\cite[Theorem~1.1, Proposition~4.1 and Remark~4.5]{Korsky}
for the three-term Erd\H{o}s--S\'ark\"ozy problem.

For the ternary implication we recall Korsky's reduction. If three binary
words $x,y,z$ give a nonconstant progression in that order, $x+z$ and $2y$
are different ternary words of equal sum. Indeed, coordinatewise equality
would give $x=y=z$. Conversely, subtract two colliding ternary words and,
if all entries are even, divide the difference by two. This gives a nonzero
relation with coefficients in $\{-2,-1,0,1,2\}$, at least one of them odd.
Write the coefficients coordinatewise as $x_i+z_i-2y_i$ with binary digits.
At an odd coefficient one can interchange $x_i,z_i$. This changes the
first endpoint sum by $\pm a_i\ne0$ and fixes the midpoint sum, so one
choice gives a nonconstant progression. Injectivity on ternary words
therefore follows from progression-freeness. Integer injectivity implies
$1$-separation, which proves both implications in \eqref{ng:consequences}.

\medskip
\noindent\textit{Plan of the proof.}
Separation gives the identity $f^2=D_n f$ for the interval density of Section~\ref{sec:finite}.
Thus the scalar spectrum in Proposition~\ref{prop:4.3} is still exactly Gaussian
when $D_n$ tends to a number slightly larger than $c$. The Gaussian
submeasure in Lemma~\ref{lem:4.4}, however, has smaller mass. On subtracting it we
can no longer use $\ngG(0)=0$ on the remainder. We replace the differentiation
in Section~\ref{sec:coef} by a comparison of squared differences at finitely many
dyadic scales. We give the changes to Sections~3--6 for both radices.

The comparison has two parts. In Section~\ref{ng:kernel} we obtain a
lower bound on a sum of squares $Q(x)$ in terms of the remaining
spectrum $V(x)$. Its coefficient is $1/2$, up to an additive error
proportional to $\kappa$. For the reverse bound we split the zeros
according to their distances from the centers in Lemma~\ref{lem:5.1}.
The nearby zeros can be numerous at a single scale, but their total
contribution is small after averaging. The distant zeros enter a
coefficient controlled by evaluating the product at a large imaginary
height. These estimates yield an upper bound with coefficient strictly
less than $1/2$ and with errors small enough to preserve the difference.

\subsection{The separated rows and their marks}\label{ng:rows}
Suppose \eqref{ng:claim} fails along a sequence $n\to\infty$ with fixed $q$.
Reversing a digit at a negative entry translates the list of sums, so
we may take all $a_i>0$. Define
\[
 L^2=\tfrac13+v_q\sum_{i=1}^n a_i^2,\qquad
 D_n=L/q^n,\qquad d_n=\max(1/2,\max_i a_i)/L .
\]
The variance of a uniform digit sum plus independent uniform noise on
$[-1/2,1/2]$ is $L^2/4$. Lemma~\ref{lem:spacing} gives $L^2/4\ge q^{2n}/12$. Indeed, the variance
of the $q^n$ separated points is at least $(q^{2n}-1)/12$ before the
noise is added. Failure of \eqref{ng:claim} therefore gives
$d_n=O(n^{-1/2})$ and $D_n^2\le(c+\kappa)^2+1/(3q^{2n})$.

Append the binary tail $a_{n+j}=2^{-j}$ for $j\ge1$. Write $q_i=q$
on the original row and $q_i=2$ on the tail, $h_i=a_i/L$, and let $J_i$
be independent uniform digits centered at zero, with values
$j-(q_i-1)/2$, $0\le j<q_i$. Then
\[
 \sum_i v_{q_i}h_i^2=1,\quad \sup_i h_i=d_n,\qquad
 X=\sum_i h_i J_i,\qquad \ngE X^2=1/4 .
\]
The tail supplies exactly the uniform noise divided by $L$. The density
$f$ of $X$ is $D_n$ on the disjoint interval interiors and zero elsewhere
up to a null set. In particular $f^2=D_n f$. Write
\[
 p(x)=e^{-2x^2},\qquad
 p_l(u)=\frac{\sin(lu/2)}{l\sin(u/2)},\qquad
 P(t)=\ngE e^{\ngi t X}=\prod_i p_{q_i}(h_it),
\]
using continuous values at removable singularities.
Since $\log p_l(u)=-v_l u^2/8+O(u^4)$ near zero and
$\sum_i h_i^4\le d_n^2$, $P(z)\to e^{-z^2/8}$ locally uniformly on
$\mathbb C$. Hence $X$ converges in law to $cp(x)\ngd x$. Applying
$\mathbb P(|X|\le u)\le2uD_n$ and then letting $u\downarrow0$, we may
pass to a subsequence with
\begin{equation}\label{ng:band}
 D_n\to D\in[c,c+\kappa],\qquad
 \beta=c/D,\qquad 0\le1-\beta\le\kappa/c .
\end{equation}

For $1\le j<q_i$ let $\omega_{ij}=2\pi j/q_i$. In formulas for a fixed
pair write $\omega=\omega_{ij}$. Define
\[
 w_{ij}=h_i^2\csc^2(\omega/2),\qquad
 \Lambda_{ij}=(\omega+2\pi\ngZ)/h_i,\qquad
 T_{ij}(t)=\frac{p_{q_i}(h_it-\omega)}{p_{q_i}(h_it)},\qquad
 G_{ij}=PT_{ij}.
\]
The sole binary mark has weight $h_i^2$. Each of the two ternary marks
has weight $4h_i^2/3$. Thus $\sum_{i,j}w_{ij}=1$.
The transform $G_{ij}$ is real on the real axis and is obtained by inserting
the mark $e^{-\ngi\omega J_i}$ in the expectation defining $P$. The
corresponding complex density $f_{ij}$ satisfies $|f_{ij}|\le f$.

For Schwartz tests with compactly supported Fourier transforms, using the
convention $\widehat\varphi(t)=\int e^{-\ngi tx}\varphi(x)\ngd x$, put
\[
 W_{ij,\lambda}^{\varphi}
 =\int G_{ij}(t)\widehat\varphi(t-\lambda)\frac{\ngd t}{2\pi},
 \qquad
 \mathcal B_n(\varphi,\psi)
 =\frac1{cD_n}\sum_{i,j}w_{ij}\sum_{\lambda\in\Lambda_{ij}}
 W_{ij,\lambda}^{\varphi}\overline{W_{ij,\lambda}^{\psi}} .
\]
Since $e^{\ngi\lambda h_i}=e^{\ngi\omega}$ for $\lambda\in\Lambda_{ij}$,
we replace $(-1)^k$ by $e^{\ngi k\omega}$ when folding onto $[0,h_i)$
in the proof of~\eqref{eq:3.5}. With $u=\varphi f_{ij}$ and $w=\psi f_{ij}$, this gives
\[
 \sum_{\lambda\in\Lambda_{ij}}
 W_{ij,\lambda}^{\varphi}\overline{W_{ij,\lambda}^{\psi}}
 =h_i\sum_{k\in\ngZ} e^{-\ngi k\omega}
       \int u(x)\overline{w(x+kh_i)}\ngd x .
\]
Indeed $W^\varphi_{ij,\lambda}=\int e^{\ngi\lambda x}u(x)\ngd x$.
Use $|f_{ij}(x)f_{ij}(x+kh_i)|\le D_n f(x)$ almost everywhere and the mesh bound
$h_i\sum_k|\psi(x+kh_i)|\le\|\psi\|_1+d_n\|\psi'\|_1$.
The diagonal estimates and Cauchy--Schwarz give absolute convergence.
After summing and passing to the limit we obtain
\begin{equation}\label{ng:comparison}
 \limsup_n|\mathcal B_n(\varphi,\psi)|
 \le \left(\int p(x)|\varphi(x)|\ngd x\right)\|\psi\|_1 .
\end{equation}

\subsection{The limiting spectrum}\label{ng:spectrum}
Sample $t$ with law $P(t)^2\ngd t/(2\pi D_n)$ and set
$F_n(z)=P(t+z)/P(t)$. Write $A(H)=H'(0)^2-H''(0)$ when $H(0)=1$.
By Plancherel,
\[
 \ngE_n F_n'(0)^2=\frac1{D_n}\int |P'(t)|^2\,\frac{\ngd t}{2\pi}
 =\frac1{D_n}\int x^2 f(x)^2\ngd x=\tfrac14,\qquad
 \ngE_n A(F_n)=\tfrac12 ,
\]
where the last equality uses integration by parts. The binary tail gives a bounded,
compactly supported density, so $P,P',P''$ belong to $L^2$ by Plancherel.
All the zeros of $P$ are real and are precisely the marked lattices
with multiplicities, since the tail product converges normally and
has no further zeros. For a single factor, off its zeros,
\[
 -4(\log |p_l|)''(u)=
 \begin{cases}
  \sec^2(u/2),&l=2,\\
  8(2+\cos u)/(1+2\cos u)^2,&l=3 .
 \end{cases}
\]
These expressions are at least $v_l$. In the second case use
$3(2+t)-(1+2t)^2=(1-t)(5+4t)\ge0$ for $-1\le t\le1$.

We detail the inputs to the compactness argument of Section~\ref{sec:translates}.
Hadamard factorization gives $A(F_n)=\sum_b b^{-2}$, where $b$ runs
over the zeros of $F_n$ with multiplicities. A factor whose translated
zeros all lie outside $[-R,R]$ contributes at least $v_{q_i}h_i^2/4$.
Discarding the other factors therefore gives
\[
  \sum_{|b|>R}b^{-2}\ge
  \tfrac14(1-\tfrac83 d_n^2\,\#\{b:|b|\le R\}).
\]
The two moment bounds above give tightness as in Lemma~\ref{lem:4.1}.
At each fixed radius avoiding limiting zeros the count stabilizes on the
locally uniform coupling, so the escaped inverse-square mass is at least
$1/4$. Thus along a subsequence the limit has the representation
\begin{equation}\label{ng:factor}
 F(z)=e^{-az^2/2+\lambda z}\prod_b(1-z/b)e^{z/b},
 \qquad a=\gamma/4\ge1/4,\quad \lambda\in\ngR,\quad \sum_b b^{-2}<\infty .
\end{equation}
From now on $b$ denotes a zero of the function under consideration.
The strip decay and the change-of-origin identity \eqref{eq:4.4} apply, since the
latter uses only translation of the sampling measure.

Put $g=F/\|F\|_2$, $K=2\pi c$ and $R_g(s)=\int g(u)g(u+s)\ngd u$.
Here $\ngE_n F_n(s)=P(s)$ by $f^2=D_n f$, and $\ngE_n F_n(s)^2=1$
by translation. Passing to first moments and using \eqref{eq:4.4} gives
$\ngE R_g(s)=e^{-s^2/8}$. The argument of Proposition~\ref{prop:4.3} yields
\begin{equation}\label{ng:full}
 \ngE|\ngG(x)|^2=Kp(x)\quad\text{a.e.},\qquad
 \ngE A(F)=2\ngE\|g'\|_2^2=\tfrac12 .
\end{equation}
In particular the nonnegative $A(F_n)$ are uniformly integrable.
By \eqref{eq:4.9}--\eqref{eq:4.10}, which use only \eqref{ng:factor} and the full spectrum,
\begin{equation}\label{ng:vertical}
 \ngE\int |g(s+\ngi v)|^2\ngd s=e^{v^2/2},\qquad
 |g(s+\ngi v)|^2=g(s)^2 e^{av^2}\prod_b
      \left(1+\frac{v^2}{(s-b)^2}\right)
\end{equation}
off the real zeros. Fatou's lemma as $v\to\infty$ gives $a\le1/2$ almost surely.

Retaining bounded $t$-intervals before taking the limit as in Lemma~\ref{lem:4.4}
gives a submeasure of the law of $F$, the image of
$e^{-t^2/4}\ngd t/(2\pi D)$ under $t\mapsto(z\mapsto e^{-z^2/8-tz/4})$.
This measure has mass $\beta/\sqrt2$. Its samples have $a=1/4$ and no
zeros, and their normalized transforms have squared modulus
$4\sqrt\pi\,p^2$. The contribution to \eqref{ng:full} is therefore
$K\beta p^2$. Use $\ngEs$ for integration against
the positive remainder without normalization. Then
\begin{equation}\label{ng:V}
 V(x)=\ngEs|\ngG(x)|^2=K(p(x)-\beta p(x)^2)\qquad\text{for a.e. }x.
\end{equation}
As in Section~\ref{sec:geometry}, put
\[
 B^2=\frac{\sqrt{\pi/\nu}}{(2\pi)^2}
       \int e^{\nu x^2}|\ngG(x)|^2\ngd x,\qquad \nu=16/9.
\]
By \eqref{ng:full}, $\ngE B^2=9/(8\sqrt\pi)<1$. Lemma~\ref{lem:5.1} and \eqref{eq:6.2}
therefore apply. They give integrable bounds for the squared Fourier
transforms and the sums below, so \eqref{ng:full} and \eqref{ng:V}
hold at every frequency by continuity. In particular $V(0)=K(1-\beta)$
may be positive.

\subsection{Comparison at a nonzero frequency}\label{ng:kernel}
Use the functions and kernel of Section~\ref{sec:kernel},
\[
 q_b(s)=g(s)/(s-b),\qquad M_b(x)=e^{\ngi bx}\widehat q_b(x),\qquad
 C(x,y)=\frac4K\ngEs\sum_b M_b(x)\overline{M_b(y)} .
\]
The submeasure removed above contributes nothing to this kernel.
We first verify that
\begin{equation}\label{ng:C}
 |C(x,y)|\le \min(p(x),p(y)).
\end{equation}
The modification of Proposition~\ref{prop:6.2} is at the poles. For $\lambda\in\Lambda_{ij}$
the sine quotient gives the exact identity
\[
 \sqrt{w_{ij}}T_{ij}(\lambda+u)=(-1)^j\frac2u
  \left(\frac{h_i u}{2}\cot\frac{h_i u}{2}+
        \frac{h_i u}{2}\cot\frac{\omega_{ij}}2\right).
\]
On every fixed window $|u|\le R$ the bracket equals $1+O_R(d_n)$,
uniformly for both radices. The two signs in the product cancel.

Indeed, expand the two integrals in $\mathcal B_n$ at $t,t+s$, with
both test transforms supported in $[-R,R]$. Write $b=\lambda-t$ and put
\[
 \Phi_s(F_n)=4\sum_b\frac{F_n(s)}{(-b)(s-b)}
         \widehat\varphi(-b)\overline{\widehat\psi(s-b)} .
\]
As in \eqref{eq:6.5}, the form is the integral against $\ngd s/K$ over
$[-2R,2R]$ of $\ngE_n\Phi_s(F_n)$ with the two brackets at $-b,s-b$
inserted in each summand before taking the expectation. Indeed
$P(t)P(t+s)=P(t)^2 F_n(s)$, and each lattice point contributes once
per marked class containing it.
For fixed $s$ the exceptional poles have sampling probability zero.
By Cauchy--Schwarz and the inverse-square identity at $t,t+s$, both
absolute sums, with and without the brackets, are bounded for large $n$ by
\[
 C_{\varphi,\psi}|F_n(s)|\sqrt{A(F_n)A(\mathcal T_s F_n)},
 \qquad (\mathcal T_s H)(z)=H(s+z)/H(s).
\]
On any event $E$ the integral of this bound is at most
$C_{\varphi,\psi}(\ngE_n[\mathbf{1}_E A(F_n)]\,\ngE_n A(F_n))^{1/2}$
by translation. This justifies Fubini, gives uniform integrability and
allows removal of the brackets with $O_{\varphi,\psi}(d_n)$ error
before coupling. The resulting functional depends only on the zeros
with multiplicities and on $F_n$ itself. As in Proposition~\ref{prop:6.2},
the divided difference $F_n(s)/(s-b)$ extends continuously at a zero
and converges under locally uniform convergence with matching zeros.
The preceding bound is uniform in $s$, so we may integrate the limiting
expectations. Under \eqref{eq:4.4} the zero $b$ becomes $b-u$, and
$g(u)^2(\mathcal T_u F)(s)=g(u)g(u+s)$. Changing variables to $u,u+s$
gives the limit, by \eqref{eq:6.2} and Fourier inversion,
\[
 \begin{aligned}
 &\frac4K\ngE\sum_b
 \left(\int q_b(u)\widehat\varphi(u-b)\ngd u\right)
 \overline{\left(\int q_b(w)\widehat\psi(w-b)\ngd w\right)}\\
 &\hspace{18mm}=\iint\varphi(x)\overline{\psi(y)}C(x,y)\ngd x\ngd y .
 \end{aligned}
\]
Applying \eqref{ng:comparison} to the approximate identities of
Proposition~\ref{prop:6.2} and using Hermitian symmetry proves \eqref{ng:C}.

For each sample put
\[
 \ngQ_g(x)=a|\ngG(x)|^2+\sum_b|M_b(x)-M_b(0)|^2,\qquad
 Q(x)=\ngEs\ngQ_g(x).
\]
In view of \eqref{eq:6.1}, $M_b(x)-M_b(0)$ measures the change
at the zero $b$ over the frequency interval from $0$ to $x$.
This difference remains useful even when $\ngG(0)\ne0$.
We claim that
\begin{equation}\label{ng:lower}
 Q(x)\ge \tfrac12 V(x)-\pi\kappa .
\end{equation}
The first assertion of Lemma~\ref{lem:6.1} applies with $a=\gamma/4$.
Its proof uses the product representation, the mean autocorrelation
and the integrability bounds, all of which hold here. Thus
\[
 \ngE\left[a|\ngG(x)|^2+\sum_b|M_b(x)|^2\right]=\tfrac K2 p(x).
\]
On the Gaussian submeasure $a=1/4$ and there are no zeros.
Subtracting its contribution $\beta Kp(x)^2/4$ and multiplying by
$4/K$ gives
\begin{equation}\label{ng:diag}
 C(x,x)=2p(x)-\beta p(x)^2-\frac4K\ngEs[a|\ngG(x)|^2].
\end{equation}
Expand the square in $\ngQ_g$ and apply \eqref{ng:diag} at $x,0$
and \eqref{ng:C} at $(x,0)$. More explicitly,
\[
 \frac4K Q(x)=\frac4K\ngEs[a|\ngG(x)|^2]+C(x,x)+C(0,0)-2\operatorname{Re}C(x,0).
\]
The term containing $a$ at frequency $x$ cancels. At zero its analogue
is bounded above by $2V(0)/K=2(1-\beta)$ since $a\le1/2$. Thus
\[
 \frac4K Q(x)\ge 2-\beta(1+p(x)^2)-2(1-\beta)
 =\beta(1-p(x)^2).
\]
Subtracting $2V(x)/K$ leaves a lower bound
$\beta(1+p(x)^2)-2p(x)\ge-2(1-\beta)$. Equation \eqref{ng:band}
now gives \eqref{ng:lower}.

\subsection{Localization and the two signed masses}\label{ng:local}
The parameters for the rest of the proof are
\begin{equation}\label{ng:params}
 H=2^{64},\quad \theta=H^{-4},\quad \rho=H^{-10},\quad
 m=H^{48},\quad h=2^{-2m},\quad r_i=2^{-i-4}\quad(1\le i\le m).
\end{equation}
Thus $\kappa=h^2$ since $4m=2^{3074}$. At any scale $r=r_i$ we have
$h\le\rho r$ and $2r\le1/16$. Write $\ngav_r$ for averaging $x$ on $[r,2r]$.
On this interval $p(x)\ge1/2$ and $1-p(x)\ge x^2$.
Since $K>4$ and $\beta\le1$, \eqref{ng:V} gives
\begin{equation}\label{ng:Vr}
 \ngav_r V(x)\ge r^2 .
\end{equation}
We will prove an upper bound for $\ngav_r\ngQ_g$ with coefficient
$1/2-\theta$ in front of $\ngav_r|\ngG|^2$. The errors will be controlled
after division by $r^2$ and averaging over $i$.

Work first with a single sample. Choose the centers once for all scales. Use the centers $z_j=u_j+\ngi v_j$
and cells $I_j$ in the proof of Lemma~\ref{lem:5.1}. Here and below $j$ runs
over at most two cells. Set $D_0(s)=\sum_b|s-b|^{-2}$ and let
$\ell=|u_1-u_2|$ for two centers, $\ell=0$ for one. The proof of that
lemma gives
\begin{align}
 &a+\sum_b|z_j-b|^{-2}\le5/8,\qquad
 \ell\ge100\max(v_1,v_2)\quad\text{if there are two centers},\label{ng:centers}\\
 &g(s)^2(1+D_0(s))\le
 4B^2\exp[-(|s-u_j|+v_j)^2/512^2],\qquad s\in I_j\ \text{a.e.}
 \label{ng:env}
\end{align}
Indeed, the denominator in the last estimate of that proof is
$16\cdot102^2<512^2$. For two centers, the Gram identity there and
$|g'(z_j)/g(z_j)|\le2v_j$ give
\begin{equation}\label{ng:gram}
 \left|\sum_b\frac1{z_1-b}\frac1{\overline{z_2}-b}+a\right|\le 4/100 .
\end{equation}
In particular, writing $R=2^{20}$, we have
\begin{equation}\label{ng:moment}
 \int_{I_j}(1+|s-u_j|+v_j)|g(s)|(1+\sqrt{D_0(s)})\ngd s\le 2^{50}B .
\end{equation}
On the part with $|s-u_j|+v_j>R$ the bound is $2^{-2000}B$.
For both estimates integrate $8B(1+t)e^{-t^2/2^{19}}$ on the appropriate
half-line, using $t=|s-u_j|+v_j$. For $t\ge1$ one may replace $1+t$
by $2t$, leaving a tail from $R$ bounded by $2^{22}B e^{-2^{21}}$.

Write
\[
 G_j(x)=\int_{I_j}g(s)e^{-\ngi xs}\ngd s,\quad
 F_j(x)=e^{\ngi xu_j}G_j(x),\quad c_j=G_j(0),\quad
 P_{\mathrm c}(x)=\sum_j c_j e^{-\ngi xu_j}.
\]
Thus $|F_j'|\le2^{50}B$ and $|\ngG(x)-P_{\mathrm c}(x)|\le2^{51}B|x|$.
The following bound replaces the exact vanishing of the signed mass
used in Lemma~\ref{lem:6.3}. Define a single measurable quantity, common to all scales,
\[
 W=2^{55}B+h^{-1}|\ngG(0)|
        +8h^{-1}\left(\frac1h\int_0^h|\ngG(y)|^2\ngd y\right)^{1/2}.
\]
Since $K<6$, $c>1/2$ and $V(y)\le K(2y^2+\kappa/c)\le24h^2$ on $[0,h]$,
\begin{equation}\label{ng:W}
 \ngEs W^2\le3(2^{110}+24+64\cdot24)<H^2,\qquad
 \min(\ell,h^{-1})\sum_j|c_j|\le W .
\end{equation}
For the second assertion only the two-center case needs proof. As $c_j$
are real,
\[
 \frac1h\int_0^h |P_{\mathrm c}(y)|^2\ngd y
  =c_1^2+c_2^2+2c_1c_2\frac{\sin(h\ell)}{h\ell}
  \ge\tfrac18\min(1,h^2\ell^2)(c_1^2+c_2^2).
\]
Here $1-|\sin t/t|\ge\min(1,t^2)/8$ follows from the sine series for
$0\le t\le2$ and $|\sin t|\le1$ thereafter. Taking square roots and
using the bound on $P_{\mathrm c}-\ngG$ gives
\[
 \min(\ell,h^{-1})\sum_j|c_j|\le
 4h^{-1}\left(\frac1h\int_0^h|\ngG(y)|^2\ngd y\right)^{1/2}+2^{53}B
 \le W .
\]
In particular
\begin{equation}\label{ng:G}
 |\ngG(x)|\le7rW\quad(0\le x\le2r).
\end{equation}
Indeed, $|P_{\mathrm c}(x)|\le|\ngG(0)|+\min(2,2r\ell)|c_2|$, omitting the
last term for one center. As $r\ge h$, the two terms are at most $hW$ and $2rW$,
and the approximation error is at most $4rW$.

\subsection{Splitting the zeros and averaging over scales}\label{ng:split}
For each zero let $d_b=\min_j|z_j-b|$. At scale $r$ put
\[
 \ngF_r=\{b:d_b>1/(\rho^2r)\},\qquad
 N_r=\#\{b:d_b\le1/(\rho^2r)\}.
\]
Only the second set needs an average over scales. From \eqref{ng:centers},
$\sum_b d_b^{-2}\le5/4$. For each $b$ the sum of $r_i^2$ over
$r_i\le1/(\rho^2d_b)$ is at most $2/(\rho^4 d_b^2)$. Consequently
\begin{equation}\label{ng:count}
 \sum_{i=1}^{m}r_i^2 N_{r_i}\le3\rho^{-4}.
\end{equation}
By \eqref{eq:6.1}, $M_b'(x)=-\ngi e^{\ngi bx}\ngG(x)$. Thus \eqref{ng:G} gives
\begin{equation}\label{ng:near}
 \sum_{b\notin\ngF_r}|M_b(x)-M_b(0)|^2
 \le 256 r^4 W^2N_r\qquad (0\le x\le2r).
\end{equation}

For $b\in\ngF_r$ replace the reciprocal on each cell by its value at
$z_j$. In $\ell^2(\ngF_r)$ set
\[
 X_j=((z_j-b)^{-1})_{b\in\ngF_r},\quad A_j=a+\|X_j\|^2,\quad
 P_x=\sum_j G_j(x)X_j,\quad U_x=\operatorname{diag}(e^{\ngi xb}).
\]
By \eqref{ng:centers}, $A_j\le5/8$. Write $M(x)=(M_b(x))_{b\in\ngF_r}$.
For any real $x$,
\begin{equation}\label{ng:far}
 \|M(x)-U_x P_x\|\le2\rho^2 rW .
\end{equation}
In fact the vector of reciprocal differences at $s\in I_j$ has norm
at most $\rho^2r|s-z_j|\sqrt{D_0(s)}$. Integrate against $|g(s)|$ and
use \eqref{ng:moment}. Write
\[
 U(x)=a|\ngG(x)|^2+\|M(x)-M(0)\|^2 .
\]

\smallskip
\noindent\textit{Two centers with $\ell\le1/(\rho r)$.}
Since $|z_1-z_2|\le2\ell$ and $\|X_j\|\le1$,
$\|X_1-X_2\|\le2\ell\rho^2r\le2\rho$. The full Gram estimate
\eqref{ng:gram} gives
\[
 4\|X_1\|^2-8\rho\le\|X_1+X_2\|^2
 \le 5/4-4a+8/100,
\]
by extending the sum of squared moduli to all zeros. Indeed, the lower bound follows by comparing $X_1+X_2$ with $2X_1$.
Thus $4A_1\le5/4+8/100+8\rho<3/2$.
Here $\ell\le1/h$, so $|G_2(x)|\le W/\ell+2rW$ on $[0,2r]$ by
\eqref{ng:W}. It follows that
\[
 \|P_x-\ngG(x)X_1\|\le 2\ell\rho^2r(W/\ell+2rW)\le6\rho rW.
\]
Using this at $0,x$, \eqref{ng:far} and $|\ngG(0)|\le hW$, we obtain
$\|M(x)-M(0)-U_x\ngG(x)X_1\|\le17\rho rW$.
The error on squaring is bounded by
$(2\cdot7\cdot17+17^2)\rho r^2 W^2$ by \eqref{ng:G}. Hence
\begin{equation}\label{ng:close}
 U(x)\le(1/2-\theta)|\ngG(x)|^2+2^{10}\rho r^2W^2 .
\end{equation}

\smallskip
\noindent\textit{One center or two with $\ell>1/(\rho r)$.}
For a single center $|c_1|\le hW$. For two centers use \eqref{ng:W}.
In either case $|c_j|\le\rho rW$ and $|G_j(x)|\le3rW$ on $[0,2r]$.
By \eqref{ng:far}, $\|M(x)-M(0)-U_xP_x\|\le6\rho rW$, while
$\|P_x\|\le6rW$. The error in the square is at most $108\rho r^2W^2$. For two centers, integration by parts gives
\[
 |\ngav_r G_1(x)\overline{G_2(x)}|
 \le\frac{2\sup|F_1F_2|+r\sup|(F_1\overline{F_2})'|}{r\ell}
 \le24\rho r^2W^2 .
\]
This controls both the cross term of $\|P_x\|^2$ and that of
$|\ngG(x)|^2$. With $t_j=(A_j-1/2+\theta)_+$ we obtain
\begin{equation}\label{ng:sep}
 \ngav_r U(x)\le(1/2-\theta)\ngav_r|\ngG(x)|^2
       +2^{10}\rho r^2W^2+\sum_j t_j\ngav_r |G_j(x)|^2 .
\end{equation}
Indeed the coefficient of the cross product before taking twice the
real part is $a+\langle X_1,X_2\rangle$, of modulus at most $5/8$.
Use $A_j\le1/2-\theta+t_j$ on the diagonal and combine the two cell
squares back into $|\ngG|^2$ with the same cross-term estimate. The three
errors cost at most $108+2(5/8)24+24<2^{10}$ in units of $\rho r^2W^2$.

\subsection{Controlling the coefficient by a vertical translate}\label{ng:height}
It remains to estimate the last term of \eqref{ng:sep}. The coefficient
$A_j$ includes the inverse squares from the distant zeros. We control
this enlarged coefficient by retaining those zeros in \eqref{ng:vertical}
at height $v=\theta^{-1/2}=H^2$. Put
\[
 J_v=e^{-v^2/2}\int_{\ngR}|g(s+\ngi v)|^2\ngd s,\qquad
 \mathcal E=16e R^5\theta^2 J_v+2R^2\rho^2W^2+2^{-3900}B^2 .
\]
By \eqref{ng:vertical}, $\ngEs J_v\le1$. With \eqref{ng:W} we get
\begin{equation}\label{ng:err}
 \ngEs\mathcal E\le16e\,2^{100}H^{-8}
                       +2^{41}H^{-18}+2^{-3900}<H^{-6}/100 .
\end{equation}

For each cell in the case of \eqref{ng:sep} let
$L_j=\int_{I_j}|s-u_j||g(s)|\ngd s$. We claim that
\begin{equation}\label{ng:cell}
 t_j L_j^2\le\mathcal E,\qquad
 t_j\ngav_r |G_j(x)|^2\le r^2(2\rho^2W^2+8\mathcal E).
\end{equation}
The second estimate follows from the first since
$|G_j(x)|\le|c_j|+2rL_j\le\rho rW+2rL_j$ and $t_j\le1$.

For $|s-u_j|\le R$ and $b\in\ngF_r$ we have
$\sqrt{(s-b)^2+v^2}\le |z_j-b|+R+v$. Thus
\[
 \sum_{b\in\ngF_r}\frac1{(s-b)^2+v^2}
 \ge(1-2(R+v)\rho^2r)\|X_j\|^2
 \ge \|X_j\|^2-\theta .
\]
Here we used $(1+t)^{-2}\ge 1-2t$ for $t\ge0$ and $2(R+v)\rho^2r\le\theta$. Apply $\log(1+t)\ge t/(1+t)$ to the factors in $\ngF_r$ in
\eqref{ng:vertical}. On the same interval, almost everywhere,
\begin{equation}\label{ng:vertical2}
 e^{-v^2/2}|g(s+\ngi v)|^2
 \ge g(s)^2\exp((A_j-1/2-\theta)/\theta)
       \prod_{b\notin\ngF_r}\left(1+\frac{v^2}{(s-b)^2}\right).
\end{equation}
Since $u e^{-u}\le1/e$ for $u\ge0$, taking $u=t_j/\theta$ when
$t_j>0$ gives
\[
 t_j\exp(-(A_j-1/2-\theta)/\theta)\le e\theta .
\]

First suppose $v_j\le R$ and there is a zero $b$ with $|b-u_j|\le R$.
Then $d_b\le2R<1/(\rho^2r)$, so its factor remains in the product
in \eqref{ng:vertical2}. On $I'_j=I_j\cap[u_j-R,u_j+R]$ this factor
is at least $1/(4R^2\theta)$. Consequently
\[
 t_j\int_{I'_j}g(s)^2\ngd s\le4eR^2\theta^2 J_v .
\]
The second power of $\theta$ is essential here. By Cauchy--Schwarz
on $I'_j$ and the tail bound following \eqref{ng:moment},
\[
 L_j^2\le4R^3\int_{I'_j}g(s)^2\ngd s+2^{-3999}B^2 ,
\]
which proves the first inequality of \eqref{ng:cell} in this case.

If $v_j>R$, then $L_j\le2^{-2000}B$. In the remaining case $g$ has
one sign on $I'_j$, so
\[
 L_j\le R|c_j|+(R+1)2^{-2000}B
      \le R\rho r W+(R+1)2^{-2000}B.
\]
Squaring proves \eqref{ng:cell} in both cases. This also covers
zero-free samples on the remainder.

\subsection{Conclusion of the proof}
To finish the proof of Theorem~\ref{ng:thm}, at each scale add \eqref{ng:near} to either \eqref{ng:close} or
\eqref{ng:sep} and use \eqref{ng:cell} for at most two cells. Divide
by $r^2$ and average over the $m$ scales. By \eqref{ng:count},
\begin{align*}
 &\frac1m\sum_{i=1}^{m}\frac1{r_i^2}\,
   \ngav_{r_i}\left[\ngQ_g(x)-(1/2-\theta)|\ngG(x)|^2\right]\\
 &\hspace{25mm}\le
 \left(\frac{768\rho^{-4}}m+2^{10}\rho+4\rho^2\right)W^2
 +16\mathcal E .
\end{align*}
Both sides now involve only measurable functions of the sample. In
particular no measurable choice of centers is required. Integrating
against the remainder and applying \eqref{ng:W} and \eqref{ng:err}
bounds the right side by
\[
 768H^{-6}+2^{10}H^{-8}+4H^{-18}+\tfrac{16}{100}H^{-6}<H^{-5}.
\]
On the other hand, \eqref{ng:lower} and \eqref{ng:Vr} bound each
normalized summand after integration from below by
\[
 \theta-\pi\kappa/r_i^2\ \ge\ H^{-4}-\pi H^{-20}\ >\ H^{-5},
\]
since $h\le\rho r_i$. This contradiction proves \eqref{ng:claim}
and hence \eqref{ng:consequences}.\hfill$\square$

\endgroup

\clearpage
\section*{AI use declaration}
The author developed the qualitative proof presented in this paper.
ChatGPT was used to assist with literature searches, refine the exposition,
check and explore mathematical arguments, and prepare the \LaTeX{} manuscript.
After establishing the qualitative proof, the author used GPT-6.2 Sol (OpenAI)
to derive the quantitative improvements presented in Appendix~\ref{ng:section}. The author takes full responsibility for the final manuscript, including
all mathematical statements, proofs, and references.
\urlstyle{same}

\end{document}